\documentclass[paper,reqno,11pt]{amsart}
\usepackage{amsmath, amssymb, eucal, amscd, amstext, verbatim, enumerate, color, comment, mathrsfs}
\usepackage[plainpages=false,colorlinks,hyperindex,pdfpagemode=None,bookmarksopen,linkcolor=red,citecolor=blue,urlcolor=blue]{hyperref}
\usepackage{pdflscape}
\usepackage[all]{xy}

\newtheorem{thm}{Theorem}[section]
\newtheorem{lem}[thm]{Lemma}
\newtheorem{eg}[thm]{Example}
\newtheorem{prop}[thm]{Proposition}
\newtheorem{cor}[thm]{Corollary}
\newtheorem{defn}[thm]{Definition}
\newtheorem{rem}[thm]{Remark}
\newtheorem{ntn}[thm]{Notation}

\newtheorem{thm2}{Theorem}

\newtheorem{cor2}[thm2]{Corollary}

\newtheorem{defn2}[thm2]{Definition}

\numberwithin{equation}{section}

\newcommand{\qsp}[1]{{\mathrm{S}_\mathbf{p}^{#1}}}
\newcommand{\qsc}[1]{{\mathrm{Hom}({#1};\BC)}}
\newcommand{\qp}[1]{{\BP_{#1^{**}}^{\min}}}
\newcommand{\qpc}[1]{{\BP_{{#1}^{**}}^{\min, 0}}}

\newcommand{\smnoind}{\smallskip \noindent}

\newcommand{\sa}{{\rm sa}}

\newcommand{\wti}{\widetilde}

\newcommand{\op}{\mathrm{op}}
\newcommand{\mc}{\mathrm{c}}

\newcommand{\mq}{\mathbf{q}}

\newcommand{\ms}{\mathrm{s}}
\newcommand{\mi}{\mathrm{i}}

\newcommand{\I}{\mathrm{I}}

\newcommand{\bo}{\mathbf{1}}
\newcommand{\bc}{\mathbf{c}}

\newcommand{\BC}{\mathbb{C}}

\newcommand{\BN}{\mathbb{N}}
\newcommand{\BR}{\mathbb{R}}

\newcommand{\BM}{\mathbb{M}}
\newcommand{\BP}{\mathbf{P}}

\newcommand{\CS}{\mathcal{S}}

\newcommand{\CC}{{\mathcal{C}}}

\newcommand{\CE}{\mathcal{E}}
\newcommand{\CH}{\mathcal{H}}

\newcommand{\CP}{\mathcal{P}}

\newcommand{\CL}{\mathcal{L}}

\newcommand{\CT}{\mathcal{T}}

\newcommand{\KL}{\mathfrak{L}}

\newcommand{\KJ}{\mathfrak{J}}

\newcommand{\KB}{\mathfrak{B}}

\newcommand{\bs}{\mathbf{s}}

\newcommand{\lsp}[1]{\mathbf{max}_\ell({#1})}

\newcommand{\ba}{\mathbf{a}}

\newcommand{{\univ}}{\mathbf{u}}

\newcommand{\hull}{\mathrm{hull}}

\newcommand{\Irr}{\mathrm{Irr}}

\begin{document}
\title[Spectral theory for $C^*$-algebras]{Non-commutative spectral theory for $C^*$-algebras}

\author{Chi-Keung Ng}

\address[Chi-Keung Ng]{Chern Institute of Mathematics and LPMC, Nankai University, Tianjin 300071, China.}
\email{ckng@nankai.edu.cn; ckngmath@hotmail.com}



\date{\today}
\maketitle

\begin{abstract}
Developing on a notion of quantum sets, called ortho-sets (see, e.g., \cite{DN,Ng,PV27}), a version of Gelfand spectra for $C^*$-algebras is introduced and studied in this article.

Let $A$ be a unital (complex) $C^*$-algebra. 
Denote by $\mathbf{max}_\ell(A)$ the set of all maximal left ideals of $A$. 
We consider a Zariski type ``semi-topology'' $\mathcal{J}^A$ on $\mathbf{max}_\ell(A)$, whose ``closed subsets'' are of the form  
$$\big\{P\in \mathbf{max}_\ell(A): S\subseteq P \big\},$$
where $S\subseteq A$. 
The $C^*$-algebra structure on $A$ induces a binary relation $\not\simeq_\mathbf{c}$ on $\mathbf{max}_\ell(A)$, turning $\mathbf{max}_\ell(A)$ into an ortho-set.
We call 
$$\big(\mathbf{max}_\ell(A), \mathcal{J}^A, \not\simeq_\mathrm{c}\big)$$
the \emph{Gelfand spectrum} of $A$.
By considering ``quantum functions'' defined in a similar way as those in \cite{Ng} that are continuous with respects to $\mathcal{J}^A$, we introduce a Gelfand transform for $A$. 

When $n\in \mathbb{N}\setminus \{1,2\}$ and $A$ \textbf{either} 
\begin{enumerate}
	\item equals  $\mathbb{M}_{n}(B)$ for an arbitrary $C^*$-algebra $B$, \textbf{or}
	
	\item is $n$-homogeneous, 
\end{enumerate}
we construct merely from the Gelfand spectrum of $A$, a unital real $C^*$-algebra, and we show, via the Gelfand transform, that this algebra is real linear $^*$-isomorphic  to $A$.
The same is true for inductive limits of direct sums of algebras of the form as in (1) or (2) above.

If $A_1$ and $A_2$ are unital $C^*$-algebras, and $\alpha:\lsp{A_1}\to \lsp{A_2}$ is a Gelfand spectrum preserving bijection such that \textbf{either} 
\begin{itemize}
	\item $A_1$ and $A_2$ are inductive limits of direct sums of $C^*$-algebras of the form as in (1) or (2) above, \textbf{or}
	
	\item $A_2$ is prime and has no $2$-dimensional irreducible $^*$-representation, 
\end{itemize}
then there exists a real linear $^*$-isomorphism $\Psi:A_1\to A_2$ with 
$$\alpha(L) = \{\Psi(x): x\in L\} \qquad (L\in \lsp{A_1}).$$ 
As a consequence, the Gelfand spectra is a complete invariant, up to real linear $^*$-isomorphisms, for all simple unital $C^*$-algebras, all unital $C^*$-algebras of the form $\mathbb{M}_{n}(B)$ for $n\geq 3$ and most AH-algebras. 
\end{abstract}


\section{Introduction}

One interesting question in the study of algebras is how one can generalize the spectral theory to non-commutative rings (see \cite{Rey25}). 

\smnoind

Given a commutative (unital) ring  $R$, the set $\mathbf{max}(R)$ of maximal ideals of $R$ is called the \emph{spectrum} of $R$, when it is equipped with the Zariski topology. 
If $P\in \mathbf{max}(R)$, then the quotient ring $k_P:=R/P$ is a field. 
For each $b\in R$, the Gelfand transform, $\Theta(b)$, of $b$ is defined by: 
$$\Theta(b)(P):= b+P\in k_P \quad (P \in \mathbf{max}(R)).$$
In many cases, one can recover the ring $R$ from the Gelfand transform in the sense that  $R$ is identified with the ring of continuous sections on the bundle $\bigcup_{P\in \mathbf{max}(R)} k_P$ of fields.  

\smnoind

When $R$ is non-commutative, the topological space of maximal two-sided ideals of $R$ is certainly not good enough (some rings may admit no non-trivial two-sided ideal at all), and it is not possible to get the assignment $P\mapsto k_P$ of fields as in the commutative case. 
As said in \cite{Rey25}, there are alternative versions of spectrum with maximal two-sided  ideals being replaced by prime left ideals or the related notion of injective objects in the category of left-modules, or even prime matrix ideals. 

\smnoind

In this article, we present a quite satisfactory spectral theory for unital $C^*$-algebras in terms of maximal left ideals. 
The main tools for our study include: basic results for $C^*$-algebras (see e.g. \cite{Blackadar, BO, Dav, Dixm, Goodearl, Lin, Ped79, Ren, RS, Take}) and for $JB$-algebras (see e.g. \cite{AS, HS}), the solution of the Mackey-Gleason problem for atomic von Neumann algebras (see \cite{Chr}; see also \cite{BW92} for the general case), as well as the theory of q-closed projections (see \cite{Ake69,Ake-left-id,Ake71,APT73,Brown}).

\smnoind

Let $A$ be a unital $C^*$-algebra, $\KL^A$ be the set of all left ideals of $A$, and $\lsp{A}\subseteq \KL^A$ be the subset consisting of all maximal left ideals. 
Denote  
\begin{equation}\label{eqt:def-Hull}
\mathrm{Hull}(L):= \{P\in \lsp{A}: L\subseteq P \} \quad (L\in \KL^A).
\end{equation}
and set 
$$\CT^A:= \big\{\mathrm{Hull}(L): L\in \KL^A\big\};$$ 
equivalently, $\CT^A:= \big\{\{P\in \lsp{A}: S\subseteq P \}: S\subseteq A\big\}$.
This Zariski type construction gives a topology-like structure on $\lsp{A}$. 
It is a semi-topology as in Definition \ref{defn:orth-top}(b).
Actually, $\CT^A$ is an ``ortho-topology'' in the sense of \cite[Definition 4.1]{DN}. 

\smnoind

On the other hand, for $P\in \lsp{A}$, we consider the set  
\begin{equation}\label{eqt:Ann-P}
P^\bot := \big\{x\in A^{**}: P\cdot x= \{0\} \big\},
\end{equation}
of ``right annihilators'' of $P$ in the enveloping von Neumann algebra  $A^{**}$ of $A$. 
If $P_1,P_2\in \lsp{A}$, then we  define a binary relation as follows:  
$$P_1\not\simeq_\bc P_2 \quad \text{whenever}\quad (P_1^\bot)^*\cdot P_2^\bot = \{0\}$$ 
(the right-handed side means that  $x_1^*x_2=0$ for $x_1\in P_1^\bot$ and $x_2\in P_2^\bot$). 

\smnoind

Note that $(\lsp{A}, \not\simeq_\bc)$ is an ortho-set as in Definition \ref{defn:orth-sets} (see, e.g., \cite{DN,LNW-diam,Ng,PV27}; they are also called orthogonality spaces in \cite{PV22,Vet}).

\begin{defn2}\label{defn:Gel-sp}
Suppose that $A$ is a unital $C^*$-algebra. 
Then $\CT^A$ is called the \emph{Zariski semi-topology} on $\lsp{A}$, and the triple $(\lsp{A}, \CT^A, \not\simeq_\bc)$ is called the \emph{Gelfand spectrum} of $A$.  
\end{defn2}

By Propositions \ref{prop:PS-min-proj} and \ref{prop:pure-st} below, we know that Gelfand spectrum as in the above can be identified with the Gelfand spectrum in \cite{DN}.

It will be shown that the relation $\not\simeq_\bc$ on $\lsp{A}$ plays   more or less the role of the assignment $P\mapsto k_P$ of fields over  $\mathbf{max}(R)$.
In fact,  one obtains 
from  ``irreducible ortho-representations'' of $(\lsp{A}, \not\simeq_\bc)$ (see Definition \ref{defn:present}) an assignment  (see \eqref{eqt:assig-Hil})
$$P\mapsto {\bigcup}_{[\mu]^\BC\in \widehat{\lsp{A}}^\BC(P)}\, \CH_\mu$$
of  a bundle of Hilbert spaces to every maximal left ideal $P\in \lsp{A}$.

\smnoind

The direct sum of bounded linear operators on these bundles of Hilbert spaces produces the complex von Neumann algebras $$\ell_\infty^\mq(\lsp{A}),$$ 
of ``bounded atomic quantum-functions'' on $(\lsp{A}, \not\simeq_\bc)$ (see \eqref{eqt:def-l-infty-q}). 
Elements in $\ell_\infty^\mq(\lsp{A})_\sa$ will be called ``bounded hermitian atomic quantum-functions''.

\smnoind

In addition, we introduce the notion of $\CT^A$-continuity for elements in $\ell_\infty^\mq(\lsp{A})_\sa$ (see Definition \ref{defn:q-cont-func}(b)). 
The collection of all ``$\CT^A$-continuous bounded hermitian atomic quantum-functions'' will be denoted by 
$$C^\mq_{b}(\lsp{A})_\sa.$$ 

Using a notion of ``symmetrized GNS constructions'', we get a Jordan homomorphism (called the Gelfand transform)
$$\Theta_A^\sa:A_\sa\to \ell_\infty^\mq(\lsp{A})_\sa$$ 
(see Definition \ref{defn:sym-GNS}(b)), whose image lies inside the space $C^\mq_{b}(\lsp{A})_\sa$ (instead of the set of continuous sections on the bundle of fields, in the case of commutative rings).

\smnoind

Suppose that $A$ is a commutative $C^*$-algebra.
Then $\lsp{A} = \mathbf{max}(A)$ and the relation $\not\simeq_\bc$ is the \emph{ordinary distinctness relation}:  
$$\mathbf{max}(A)\times \mathbf{max}(A)\setminus \big\{(P,P):P\in \mathbf{max}(A)\big\}.$$ 
Moreover, the self-adjoint part $\ell_\infty^\mq(\lsp{A})_\sa$ of $\ell_\infty^\mq(\lsp{A})$ is the space 
$$\ell_\infty(\mathbf{max}(A);\BR)$$ 
of bounded real-valued function on $\mathbf{max}(A)$ (see Example \ref{eg:Q-comm}(a)), and 
$$\Theta_{A}^\sa:A_\sa \to \ell_\infty(\mathbf{max}(A);\BR)$$ 
is the usual Gelfand transform (see Example \ref{eg:C-st-X}(a)).
Moreover, the semi-topology $\CT^A$ is the usual Zariski topology, and $C^\mq_{b}(\lsp{A})_\sa$ coincides with the set $C_b(\mathbf{max}(A);\BR)$ of real-valued continuous functions on the Gelfand spectrum $\mathbf{max}(A)$ (see Example \ref{eg:C-st-X}(a)).  




\smnoind

In the non-commutative case, we have the following result, that comes from Theorems \ref{thm:recover-A}(a) and \ref{thm:sum-unital} as well as Proposition \ref{prop:real-subalg-gen-sa}(b) (see also Proposition \ref{prop:PS-min-proj}). 




\begin{thm2}\label{thm:Gelf-Mn}
(a) Let $A\neq \BC$ be a (complex) unital $C^*$-algebra without $2$-dimensional irreducible $^*$-representation. 
Then $\Theta_A^\sa$ is an injective Jordan homomorphism with $\Theta_A^\sa(A_\sa) = C^\mq_{b}\big(\lsp{A}\big)_\sa$. 
	
\smnoind 
(b) Suppose that $A$ is a unital $C^*$-algebra that is the inductive limit of direct sums of $C^*$-algebras, each of which \textbf{either}
\begin{enumerate}
	\item is of the form $\mathbb{M}_{n}(D)$ for a $C^*$-algebra $D$ and $n\in \BN\setminus \{1,2\}$, \textbf{or}
	
	\item has all its irreducible $^*$-representations being $n$-dimensional for some $n\in \BN\setminus \{1,2\}$.
\end{enumerate}
Then $\Theta_A^\sa$ extends to a real linear $^*$-isomorphism from $A$ onto the real unital  $C^*$-subalgebra of $\ell_\infty^\mq\big(\lsp{A}\big)$ generated by $C^\mq_{b}\big(\lsp{A}\big)_\sa$. 
\end{thm2}

In particular, if two unital $C^*$-algebras $A$ and $B$ are of the form as in part (b) above, and they have isomorphic Gelfand spectra, then they are isomorphic as $^*$-rings.

\smnoind 

Note that one cannot get a complex linear $^*$-isomorphism in the above, because if two unital $C^*$-algebras are Jordan $^*$-isomorphic (in particular, if they are real linear $^*$-isomorphic), then they have isomorphic Gelfand spectra. 
\smnoind

Part (b) above can be seen as a complete analogue of the Gelfand theorem for a large class of unital $C^*$-algebras.
This class includes all unital algebras of the form $\BM_{n}(B)$ for $n\geq 3$ as well as  most AH-algebras (see, e.g., \cite{Lin-loc-AH,Rord}) because every AH-algebra $A$ is an inductive limit of algebra of the form $\bigoplus_{k=1}^n B_k$ with each $B_k$ being a unital $n_k$-homogeneous algebra for some $n_k\in \BN$ 
(see, e.g., Corollary \ref{cor:AH-alg}(a)).

\smnoind

In a lot of cases, isomorphism between Gelfand spectra of unital $C^*$-algebras are induced by real linear $^*$-isomorphisms between the underlying $C^*$-algebras. 
In particular, we have the following (see parts (b) and (c) of Theorem \ref{thm:two-alg}, together with Proposition \ref{prop:real-subalg-gen-sa}(b)). 

\begin{thm2}\label{thm:primitive}
	Let $A$ and $B$ be unital $C^*$-algebras.
	Suppose there is a bijection $\alpha:\lsp{A}\to \lsp{B}$ with 
	$\alpha(\CT^{A}) = \CT^{B}$
	such that for $P,Q\in \lsp{A}$,  
	$$P \not\simeq_\bc Q \quad \text{if and only if} \quad \alpha(P) \not\simeq_\bc \alpha(Q).$$
If \textbf{either} 
	\begin{itemize}
		\item $A$ and $B$ are of the form as in Theorem \ref{thm:Gelf-Mn}(b), \textbf{or}
		\item $B$ is prime and has no $2$-dimensional irreducible $^*$-representation,  
	\end{itemize}
then one can find  a real linear $^*$-isomorphism $\Psi:A\to B$ such that 
	\begin{equation}\label{eqt:induced}
	\alpha(P) = \{\Psi(x): x\in P\} \qquad (P\in \lsp{A}).
	\end{equation}
\end{thm2}

\smnoind

Finally, as in Theorem \ref{thm:two-alg}(c) and Corollary \ref{cor:simple}(a), we have the following. 

\begin{cor2}\label{cor:simp}
Let $A$ and $B$ be unital $C^*$-algebra. 

\smnoind
(a) Suppose that $A$ and $B$ are AH-algebras such that they are inductive limits of directed systems of $C^*$-algebras of the form $\bigoplus_{k=1}^m B_k$, where each $B_k$ is a unital $n_k$-homogeneous $C^*$-algebra, for some $n_k \geq 3$. 
Then every bijection from $\lsp{A}$ to $\lsp{B}$ that respects the Gelfand spectrum structures is induced by a real linear $^*$-isomorphism from $A$ to $B$ (see \eqref{eqt:induced}). 

\smnoind
(b) If $A$ is simple and $A\not\cong \BM_2$, then any bijection from $\lsp{A}$ to $\lsp{B}$ that respects the Gelfand spectrum structures is induced by either a complex linear $^*$-isomorphism or complex linear $^*$-anti-isomorphism from $A$ to $B$. 
\end{cor2}


\section{Preliminaries}

Let us begin by fixing some notation. 


\begin{ntn}\label{ntn:gen}
	(a) All Hilbert spaces and all $C^*$-algebras (including von Neumann algebras) are over the complex field, unless otherwise stated. 
	
	\smnoind 
	(b) All $^*$-homomorphisms and Jordan $^*$-homomorphisms are assumed to be complex linear, unless otherwise stated. 
	
	\smnoind 
	(c) If $M$ is a von Neumann algebra,  then $M_*$ denotes the predual of $M$. 
	Moreover, $\BP_M$ and $\BP_M^{\min}$ are the complete orthomodular lattice of projections in $M$ and the set of minimal projections in $M$, respectively. 
If $\CH$ is a Hilbert space, then we set $\BP_\CH := \BP_{\KB(\CH)}$. 

\smnoind
(d) For a complete lattice $\CL$ and $E\subseteq \CL$, we denote by $\bigvee^\CL E$, or simply by $\bigvee E$, the supremum of $E$ in $\CL$. 
We use the convention that $\bigvee \emptyset := 0$. 
\end{ntn}




In order to prove our main theorem, we will first reformulate the Gelfand spectrum of a $C^*$-algebra in a form that is feasible for operator algebraic techniques. 

\smnoind

Let $A$ be a unital $C^*$-algebra. 
Denote by $A^{**}_\ba$ the atomic part of the enveloping  von Neumann algebra $A^{**}$ (namely, the bidual) of $A$; in other words, $A^{**}_\ba$ is the von Neumann subalgebra generated by $\BP_{A^{**}}^{\min}$.
If we set 
\begin{equation}\label{eqt:def-varphi-A}
z_A := {\bigvee}^{\BP_{A^{**}}}\, \BP_{A^{**}}^{\min}, 
\end{equation}
then $z_A$ is a central projection and 
\begin{equation}\label{eqt:def-Omega_A}
\Omega_A:x\mapsto z_A x
\end{equation}
is a surjection $^*$-homomorphism from $A^{**}$ onto $A^{**}_\ba$.

\begin{rem}\label{rem:atomic}
Let $A$ be a unital $C^*$-algebra.
Consider the canonical isometry 
\begin{equation}\label{def:kappa}
	\kappa_A:A\to A^{**}
\end{equation}
from the Banach space $A$ to its bidual (which is a $^*$-homomorphism).

\smnoind
(a) The $^*$-homomorphism $\Omega_A \circ \kappa_A:A \to A^{**}_\ba$ is injective.

\smnoind
(b) We often ignoring the map $\kappa_A$ and regard $A\subseteq A^{**}$.
Moreover, we may sometimes identify $A$ with $\Omega_A(\kappa_A(A))\subseteq A^{**}_\ba$.

In this case, a unital Jordan $^*$-representation $\pi:A\to \KB(\CH)$ extends to a normal Jordan $^*$-representation of $\ddot{\pi}: A^{**}_\ba\to \KB(\CH)$ if and only if the normal extension $\tilde\pi:A^{**}\to \KB(\CH)$ satisfies $\tilde\pi(z_A) =1$.
\end{rem}

\begin{defn}(\cite[3.11.10]{Ped79})\label{defn:open-proj}
Let $A$ be a $C^*$-algebra. 
	A projection $r\in \BP_{A^{**}}$ is an \emph{open projection of $A$} if $r$ belongs to the weak$^*$-closure $\overline{A[r]}^{\sigma(A^{**},A^*)}$ of 
	$A[r]:=  rA^{**}r \cap A$.
\end{defn}

Note that in \cite[3.11.10]{Ped79}, the strong operator topology in $\KB(\CH_\mathrm{u})$ is used instead of the weak$^*$-topology (where $(\pi_\mathrm{u}, \CH_\mathrm{u})$ is the universal representation of $A$), but  these two closures are the same. 

\smnoind

The following result is a direct consequence of \cite[3.11.10]{Ped79} and \cite[Theorem 1.5.2]{Ped79} as well as 
the fact that 
$$A[r] = L[r]\cap L[r]^\ms,$$ 
where $L[r]:= A^{**}r \cap A$ and $L^\ms := \{x^*:x\in L\}$.

\begin{lem}\label{lem:equiv-open-proj}
	The assignment $r\mapsto L[r]$ is bijection from the collection of open projections of a $C^*$-algebra $A$ onto the collections of closed left ideals of $A$. 
	In this case, one has $\overline{L[r]}^{\sigma(A^{**},A^*)} = A^{**}r$.
\end{lem}

\begin{defn}\label{defn:q-closed}(\cite{Ake71}). 
Let $A$ be a $C^*$-algebra. 

\smnoind
(a) A projection $p\in \BP_{A^{**}_\ba}$ is called a \emph{q-open projection}  of $A$ if there is a left ideal $L\subseteq A$ with the weak$^*$-closure of $L$ in $A^{**}_\ba$ being $A^{**}_\ba p$; i.e., 
\begin{equation}\label{eqt:q-open}
\overline{\Omega_A (\kappa_A(L))}^{\sigma(A^{**}_\ba, (A^{**}_\ba)_*)} = A^{**}_\ba p.
\end{equation}

\smnoind
(b) A projection $q\in \BP_{A^{**}_\ba}$ is called a \emph{q-closed projection}  of $A$ if $z_A-q$ is a q-open projection of $A$. 
Denoted by $\CC(A)$ the set of all q-closed projections. 
\end{defn}

\begin{lem}\label{lem:open-proj-q-open}
	Let $A$ be a $C^*$-algebra. 

\smnoind
(a) 
$r\mapsto \Omega_A(r)$ is a bijection from the set of open projections of $A$ onto the set of q-open projections of $A$. 

\smnoind
(b) 
$p\mapsto A^{**}_\ba p\cap A$ (see Remark \ref{rem:atomic}(b))
is an order isomorphism from the set of q-open projections of $A$ onto the set of norm closed left ideals of $A$. 

\smnoind
(c) $\BP_{A^{**}}^{\min}$ is the set of minimal elements in partially ordered set $\CC(A)\setminus \{0\}$. 
\end{lem}

In fact, by \cite[Theorem 4.3.15]{Ped79} and 
\cite[Proposition 4.3.13]{Ped79}, the restriction of $\Omega_A$  to the set of open projections is injective. 
This restriction is surjective because of Lemma \ref{lem:equiv-open-proj} and \eqref{eqt:q-open}.
These produce part (a) above. 
Moreover, part (b) comes from part (a) and Lemma \ref{lem:equiv-open-proj}, while part (c) comes from the fact that $\BP_{A^{**}}^{\min} \subseteq \CC(A)$ (see \cite[Corollary 2]{Akemann68}).

\smnoind

For $q\in \CC(A)$, Lemma \ref{lem:open-proj-q-open}(a) produces a unique open projection $r\in \BP_{A^{**}}$ of $A$ such that $q = \Omega_A(1_{A^{**}}-r) = z_A - z_A r$, and we set 
$$L_q:=A^{**}r \cap A \qquad (i.e.,\ \kappa_A(L_q) = A^{**}r \cap \kappa_A(A)).
$$ 
If $e\in \qp{A}$, then $1_{A^{**}}-e$ is an open projection, $e = z_A - z_A(1_{A^{**}}-e)$ and 
\begin{equation}\label{eqt:actual-form-of-L-q}
	L_e = A^{**}(1_{A^{**}}-e)\cap A \quad  (i.e.,\ \kappa_A(L_e) = A^{**}(1_{A^{**}}-e)\cap \kappa_A(A))
\end{equation}  
(see Remark \ref{rem:atomic}(b)). 
Under the identification of $A$ with $\Omega_A(\kappa_A(A))$, we have  
\begin{equation*}
	L_q = A^{**}_\ba (z_A - q)\cap A \qquad (q\in \CC(A)\subseteq \BP_{A^{**}_\ba}).
\end{equation*}

By Lemma \ref{lem:open-proj-q-open}(b), the assignment $q\mapsto L_q$ is a bijection from $\CC(A)$ onto the set of norm closed left ideals of $A$, and it is order reversing in both way. 
Since all maximal left ideals of $A$ are norm closed, Lemma \ref{lem:open-proj-q-open}(c) implies 
$$\lsp{A}= \{L_e: e\in \BP_{A^{**}}^{\min}\}.$$ 
This gives a bijection $\Upsilon_A: \BP_{A^{**}}^{\min}\to \lsp{A}$ with  
\begin{equation}\label{eqt:def-Upsilon-B}
\Upsilon_A(e) = L_e \qquad (e\in \BP_{A^{**}}^{\min}).
\end{equation}

Define a map $\Xi$ from  $\BP_{A^{**}_\ba}$ to the collection of subsets of $\BP_{A^{**}}^{\min}$ as 
\begin{equation}\label{eqt:def-Xi}
	\Xi(p):= \big\{e\in \qp{A}: e\leq p\big\}\qquad (p\in \BP_{A^{**}_\ba}), 
\end{equation}
and put 
\begin{equation}\label{eqt:def-bar-CC}
\CC^A:=  \Xi(\CC(A)). 
\end{equation}

We can now present the following reformulation of $(\lsp{A}, \not\simeq_\bc, \CT^A)$. 

\begin{prop}\label{prop:PS-min-proj}
	Let $A$ be a unital $C^*$-algebra. 
	Then $\Upsilon_A(\CC^A) = \CT^A$ and 
	\begin{equation*}\label{eqt:disj=q-dist}
	ef=0 \quad \text{if and only if}\quad \Upsilon_A(e) \not\simeq_\bc \Upsilon_A(f).
	\end{equation*}
	In other words, one may identify $(\lsp{A}, \not\simeq_\bc, \CT^A)$ with $(\BP_{A^{**}}^{\min}, \bot, \CC^A)$, where $\bot$ is the orthogonal relation (i.e. $e\bot f$ means $ef=0$). 
\end{prop} 
\begin{proof}
Since all maximal left ideals of $A$ are norm closed, one knows that 
$$\CT^A = \big\{\mathrm{Hull}(L): L\text{ is a norm closed left ideal of }A \big\}$$
(see \eqref{eqt:def-Hull}). 
Moreover, as said in the above, the assignment 
$$q\mapsto L_q$$
is an order reversing bijection with its inverse being order reversing.  
Hence, 
$$\Upsilon_A(\Xi(q)) = \mathrm{Hull}(L_q) \qquad (q\in \CC(A)).$$
Furthermore, for $e,f\in \BP_{A^{**}_\ba}^{\min}$, it is not hard to check that (see \eqref{eqt:Ann-P}) 
$$L_e^\bot = e A^{**}.$$ 
Consequently,  
$$(L_e^\bot)^* (L_f^\bot) = \{0\}\quad \text{if and only if}\quad  ef = 0.$$
This completes the proof. 
\end{proof}


\begin{eg}\label{eg:Gel-sp}
(a) Let $Z$ be a compact Hausdorff space and $A = C(Z)$. 
Then $\BP_{A^{**}}^{\min}\subseteq A^{**}_\ba =  \ell_\infty(Z;\BC)$.
Define a bijection 
$$\Delta: Z \to \BP_{A^{**}}^{\min}$$
such that $\Delta(z)\in \ell^\infty(Z;\BC)$ is the indicator function of $\{z\}$ for each $z\in Z$. 
Obviously, $\Delta(y)\bot \Delta(z)$ if and only if $y\neq z$.
Moreover, via the bijection between closed ideals of $C(Z)$ and closed subsets of $Z$, we know that  
\begin{equation}\label{eqt:CC-A-comm}
\CC^A  = \{\Delta(C): C\subseteq Z\text{ is a closed subset} \}.
\end{equation}
Consequently, via the map $\Delta$, one may identify $(\BP_{A^{**}}^{\min}, \bot, \CC^A)$ with the topological space $Z$. 

\smnoind
(b)	Let $n\geq 2$, and $\CP(\BC^n)$ be the set of complex vector subspaces of  $\BC^n$.
Put 
	$$\CP_1(\BC^n):= \big\{E\in \CP(\BC^n):\dim_\BC E = 1\big\}.$$
	If $\varsigma: \BP_{\BM_n} \to \CP(\BC^n)$ is the bijection defined as 
	$$\varsigma(p):=p(\BC^n) \qquad (p\in \BP_{\BM_n}),$$ 
	then 
	$\varsigma(\BP_{\BM_n}^{\min}) = \CP_1(\BC^n).$
This allows us to defined a bijection 
$$\varsigma_0:= \varsigma|_{\BP_{\BM_n}^{\min}}: \BP_{\BM_n}^{\min} \to \CP_1(\BC^n).$$ 
	For $e,f\in \BP_{\BM_n}^{\min}$, it is obvious that $e\bot f$ if and only if the two subspaces $\varsigma_0(e)$ and $\varsigma_0(f)$ are orthogonal. 
	Furthermore, we learn from $(\BM_n)^{**}_\ba = \BM_n$ that $\CC(\BM_n) = \BP_{\BM_n}$, and thus, 
$$\varsigma_0(\CC^{\BM_n}) = \big\{ \{E\in \CP_1(\BC^n):  E\subseteq F\}: F\in \CP(\BC^n)\big\}.$$
\end{eg}

Let $\qsp{A}$ be the set of all pure states of a unital $C^*$-algebra $A$. 
Define the \emph{diametral relation}  $\not\approx_2$ on $\qsp{A}$ (see \cite{LNW-diam, Ng}) by 
\begin{equation}\label{eqt:def-q-dist-qsp}
	\omega \not\approx_2 \chi \quad \text{ if and only if }\quad \|\omega - \chi\|_{A^*} = 2 \qquad (\omega, \chi \in \qsp{A}).
\end{equation}
As in \cite{DN}, we consider the following semi-topology on $\qsp{A}$: 
\begin{equation*}\label{eqt:def-CC-A}
	\bar \CC^A:=\big\{\hull(L): L \text{ is a closed left ideal of }A \big\}.
\end{equation*}
where $\hull(L):=\big\{\omega\in \qsp{A}: L \subseteq \ker \omega \big\}$. 

For $\omega\in \qsp{A}$, we use $\bs_\omega\in \BP_{A^{**}}^{\min}$ to denote the support projection of $\omega$. 
Define $\bs: \qsp{A}\to \qp{A}$ by 
\begin{equation*}\label{eqt:qsp-qp}
	\bs(\omega):=\bs_\omega \qquad (\omega\in \qsp{A}).
\end{equation*}
The following is a direct consequence of \cite[Lemma 4.3]{DN}. 

\begin{prop}\label{prop:pure-st}
The map $\bs:\qsp{A}\to \qp{A}$ is a bijection such that
	$$\CC^A = \big\{\bs(C):C\in \bar \CC^A \big\}$$
	and that $\bs(\omega)\bot \bs(\chi)$ if and only if $\omega \not\approx_2 \chi$. 
\end{prop}

Through the above and Proposition \ref{prop:PS-min-proj}, the Gelfand spectrum of $A$ in this article can be identified with the Gelfand spectrum of $A$ in \cite{DN}. 



\smnoind

Let us recall two known facts.

\begin{prop}\label{prop:q-closed-proj}
	Let $A$ be a unital $C^*$-algebra. 
	
	\smnoind 
	(a) If $F$ is a closed subset of $\BR$ and $u\in A_\sa$, then the functional calculus $\bo_F(u)$ of $u$ in $A^{**}_\ba$, with respect to  the indicator function $\bo_F$, belongs to $\CC(A)$.
	
	\smnoind 
	(b) If $v\in (A^{**}_\ba)_\sa$ such that  $\bo_F(v)\in \CC(A)$ for every closed subset $F\subseteq \BR$, then $v\in A_\sa$. 
\end{prop}

In fact, part (a) above is a direct application of \cite[Theorem A.1]{Ake-left-id}, together with Lemma \ref{lem:open-proj-q-open}(a) and the fact that $\Omega_A$ as in \eqref{eqt:def-Omega_A} is a normal (i.e., weak$^*$-continuous) $^*$-homomorphism.
Part (b) above is precisely \cite[Theorem I.1]{Ake71}. 

\smnoind

Next, we reformulate \cite[Theorem 4.7(a)]{DN} as follows. 
For completeness, we give a self-contained proof here.

\begin{prop}\label{prop:orth-bij}
	Let $A$ and $B$ be two unital $C^*$-algebras such that $A$ has no $2$-dimensional irreducible $^*$-representation. 
	If $\beta:\qp{A}\to \qp{B}$ is a bijection such that 
	$\beta(\CC^{A}) = \CC^{B}$
	and for $e,f\in \qp{A}$ one has 
	$$e f =0 \quad \text{if and only if} \quad \beta(e) \beta(f)=0,$$
	then there is a Jordan $^*$-isomorphism $\Phi:A\to B$ with  $\beta = \Phi^{**}|_{\qp{A}}$. 
\end{prop}
\begin{proof}
Define $\check \beta: \BP_{A^{**}_\ba}\to \BP_{B^{**}_\ba}$ as (see Notation \ref{ntn:gen}(d)):
$$\check \beta(r):= {\bigvee}^{\BP_{B^{**}_\ba}}\, \beta\big(\Xi(r)\big)\quad (r\in \BP_{A^{**}_\ba}),$$
where $\Xi(r):=\big\{e\in \qp{A}: e\leq r\big\}$ (see \eqref{eqt:def-Xi}). 
By definition, $\check \beta$ is order preserving. 
Moreover, since $\BP_{A^{**}_\ba}$ is atomistic and the bijection $\beta$ is bi-orthogonality preserving, for every $r\in \BP_{A^{**}_\ba}$, one has 
\begin{align}
	\check \beta(1-r)
	&  = {\bigvee}^{\BP_{B^{**}_\ba}} \big\{\beta(e):  e\in \qp{A} \text{ and } e\bot r\big\}\nonumber\\
	&  = {\bigvee}^{\BP_{B^{**}_\ba}} \big\{\beta(e):  e\in \qp{A} \text{ and } e\bot e' \text{ for each }e'\in \Xi(r)\big\}\nonumber\\
	&  =  {\bigvee}^{\BP_{B^{**}_\ba}} \big\{f\in \qp{B}: f\bot f' \text{ for each }f'\in \beta\big(\Xi(r)\big)\big\}\nonumber\\
	& = {\bigvee}^{\BP_{B^{**}_\ba}} \big\{f\in \qp{B}: f\bot \check \beta(r)\big\}
	= 1- \check \beta(r). \label{eqt:pres-ortho-comp}
\end{align}

In the same way, we define $\check \beta^\flat:\BP_{B^{**}_\ba}\to \BP_{A^{**}_\ba}$ by $\check \beta^\flat(s):= {\bigvee}^{\BP_{A^{**}_\ba}}\, \beta^{-1}\big(\Xi(s)\big)$ for each $s\in \BP_{B^{**}_\ba}$.
As above, $\check \beta^\flat$ is order preserving and $\check \beta^\flat(1-s) =1 - \check \beta^\flat(s)$  ($s\in \BP_{B^{**}_\ba}$). 
Let $r\in \BP_{A^{**}_\ba}$.
It follows from the definition that 
$$\Xi(r) \subseteq \beta^{-1}\big(\Xi(\check \beta(r))\big),$$
which gives $r \leq \check \beta^\flat\big(\check \beta(r)\big)$.
This also gives $ 1- r \leq \check \beta^\flat\big(\check \beta(1-r)\big)$.
Thus, 
$$r \geq 1 - \check \beta^\flat\big(\check \beta(1-r)\big) = \check \beta^\flat\big(1 - \check \beta(1-r)\big) = \check \beta^\flat\big(\check \beta(r)\big).$$
Hence, $r = \check \beta^\flat\big(\check \beta(r)\big)$. 
By symmetry, $s = \check \beta\big(\check \beta^\flat(s)\big)$ for any $s\in \BP_{B^{**}_\ba}$.
Consequently, $\check \beta$ is an order isomorphism. 
Using this and \eqref{eqt:pres-ortho-comp}, we conclude that $\check \beta$ is a bi-orthogonality preserving bijection.

Since $A$ has no $2$-dimensional irreducible $^*$-representation, we know that $A^{**}_\ba$ has no type $\I_2$-summand. 
Thus, Dye's theorem (see \cite{Dye}) implies that $\check \beta$ extends to a normal Jordan $^*$-isomorphism $\bar \beta:A^{**}_\ba\to B^{**}_\ba$. 
Furthermore, the condition $\beta(\CC^{A}) = \CC^{B}$ ensures that $\bar \beta(\CC(A)) = \CC(B)$ (see \eqref{eqt:def-bar-CC}). 
As $\bar \beta$ is normal, one knows from Proposition \ref{prop:q-closed-proj} that $\bar \beta(A) = B$. 
Finally, it is not hard to check that $\Phi := \bar \beta|_A$ will satisfy the requirement. 
\end{proof}











\begin{defn}\label{def:irred-Jord-st-rep}
A Jordan $^*$-representation $\Phi:A\to \KB(\CH)$ is said to be \emph{irreducible} if $\CH\neq \{0\}$ and there exists no non-trivial closed subspace of $\CH$ that is $\Phi(a)$-invariant for all $a\in A$. 
We will use $\Irr(A;\CH)$ to denote the collection of all irreducible Jordan $^*$-representations of $A$ on $\CH$. 
\end{defn}


Suppose that $\Phi:A\to \KB(\CH)$ is a Jordan $^*$-representation. 
Denote by $\overline{\CH}$ the conjugate Hilbert  space of $\CH$, and by $\xi\mapsto \overline{\xi}$ the conjugate-linear bijective isometry from $\CH$ onto $\overline{\CH}$. 
Define $\Phi^\mc:A\to \KB(\overline{\CH})$ by
\begin{equation}\label{eqt:def-pi-c}
	\Phi^\mc(a)\overline{\xi} := \overline{\Phi(a^*)\xi}\qquad (a\in A;\xi\in \CH).
\end{equation}
Obviously, we have 
\begin{equation}\label{eqt:double-c}
(\Phi^\mc)^\mc = \Phi.
\end{equation}
Let us also denote $\Phi^\op:A^\op \to \KB(\CH)$  to be the Jordan $^*$-representation  of the opposite $C^*$-algebra $A^\op$ of $A$ satisfying 
\begin{equation}\label{eqt:def-phi-op}
	\Phi^\op(a^\op)\xi = \Phi(a)\xi \qquad (a\in A; \xi \in \CH). 
\end{equation}

Let us recall a weak form of \cite[Theorem 3.3]{Storm} as follows (see also \cite[Theorem 10]{Kad51}). 


\begin{prop}\label{prop:Storm-Thm-3.3}
	Suppose that $B$ is a $C^*$-algebra and $\pi:B\to \KB(\CH)$ is a Jordan $^*$-representation. 
	Denote by $N$ the von Neumann subalgebra generated by $\pi(B)$. 
	There is a central projection $z\in \BP_N$ such that $a\mapsto \pi(a)z$ is a $^*$-homomorphism and $a\mapsto \pi(a)(1-z)$ is a  $^*$-anti-homomorphism. 
\end{prop}


As a consequence of the above, we have the following corollaries. 

\begin{cor}\label{cor:irred-Jord-rep}
	Let $A$ be a unital $C^*$-algebra, and $\pi\in \Irr(A;\CH)$. 
	
	\smnoind 
	(a) $\pi$ is either an irreducible  $^*$-representation or an irreducible  $^*$-anti-repre\-sentation. 
	In particular, $\pi(A)$ is a weak$^*$-dense $^*$-subalgebra of $\KB(\CH)$.
	
	\smnoind 
	(b) If $\pi$ is not a $^*$-representation, then $\pi^\mc$ is an irreducible $^*$-representation.

	\smnoind 
	(c)  $\pi$ extends uniquely to a surjective normal unital Jordan $^*$-homomorphism $\ddot \pi:A^{**}_\ba\to \KB(\CH)$ (see Remark \ref{rem:atomic}(b)). 
\end{cor}

\begin{cor}\label{cor:pres-sup}
Let $M$ be a von Neumann algebra and $\Phi:M\to \KB(\CH)$ is a normal unital Jordan $^*$-representation. 
Then $\Phi|_{\BP_M}$ is a lattice homomorphism such that for any $E\subseteq \BP_M$, one has $\Phi(\bigvee^{\BP_M} E) = \bigvee^{\BP_\CH} \Phi(E)$. 
\end{cor}

Let us end this preliminary with some known facts on real dual spaces of $C^*$-algebras.  

\smnoind

For a real Banach space $F$, denote $F^\flat$ to be the real Banach space dual of $F$. 
Let $E$ be a complex Banach space with an isometric conjugate linear involution $^*:E\to E$.  
For $(f,g)\in (E_\sa)^\flat\oplus (E_\sa)^\flat$, we use $f\boxplus g\in E^\flat$ to denote the function given by 
$$(f\boxplus g)(x+ \mi y) := f(x) + g(y) \qquad (x,y\in E_\sa).$$ 

\smnoind

On the other hand, for each $h\in E^*$, define $h_\mathrm{R}, h_\mathrm{I} \in (E_\sa)^\flat$ as  
$$h_\mathrm{R}(x):= \mathrm{Re}\, h(x) \quad  \text{and} \quad h_\mathrm{I}(x) = \mathrm{Im}\, h(x) \qquad (x\in E_\sa).$$
Consider the weak$^*$-continuous  real linear bijection $\upsilon_E:E^*\to E^\flat$ given by 
$$\upsilon_E (h) := h_\mathrm{R} \boxplus h_\mathrm{I} \qquad (h\in E^*).$$

\smnoind

If $A$ is a (complex) $C^*$-algebra, then $A$ is a real $C^*$-algebra and its real Banach space bidual $A^{\flat\flat}$ is a real von Neumann algebra (see, e.g., \cite{Li}). 
The canonical maps:
\begin{equation}\label{eqt:kappa-and-gamma}
\kappa_A:A\to A^{**}\quad  \text{and} \quad \gamma_A:A\to A^{\flat\flat}
\end{equation}
are (respectively, complex and real) $^*$-algebra homomorphisms.  

Our next result follows from the commuting diagram: 
\begin{equation*}
	\xymatrix{
		& A \ar[d]_{\gamma_A} \ar[r]^{\kappa_A} & A^{**} \ar[d]^{\upsilon_{A^{*}}} \\
		& A^{\flat\flat} \ar[r]^{(\upsilon_{A})^\flat} & (A^*)^\flat
	}
\end{equation*}  
(which is easily verified), together with the fact that the product on real von Neumann algebras are separately weak$^*$-continuous. 

\begin{lem}\label{lem:bidual-real-bidual}
	If $A$ is a $C^*$-algebra, then 
	$$\iota_A:=((\upsilon_{A})^\flat)^{-1}\circ \upsilon_{A^{*}}: A^{**}\to A^{\flat\flat}$$ 
	is a weak$^*$-continuous real linear $^*$-algebra isomorphism with $\iota_A\circ \kappa_A = \gamma_A$.
\end{lem}

If $E$ and $F$ are real Banach spaces and $\varphi:E\to F$ is a bounded real linear map, we denote 
$$\varphi^\flat: F^\flat \to E^\flat$$
to be the dual map of $\varphi$. 

\smnoind

The following result is easy to verify. 

\begin{prop}\label{prop:real-st-isom-left-id}
	Let $A_1$ and $A_2$ be $C^*$-algebra, and $\Psi:A_1\to A_2$ be a real linear $^*$-isomorphism. 
	
	\smnoind
	(a) $\Psi^{\flat\flat}\big(\iota_{A_1}(\qp{A_1})\big) = \iota_{A_2}(\qp{A_2})$ and $\Psi^{\flat\flat}\big(\iota_{A_1}(z_{A_1})\big) = \iota_{A_2}(z_{A_2})$.  
	
	\smnoind
	(b) For every $e\in \qp{A_1}$, one has 
	$$\iota_{A_2}\big(\Omega_{A_2}\big(\kappa_{A_2}\big(\Psi(L_e)\big)\big)\big) = \iota_{A_2}(z_{A_2})\big(A_2^{\flat\flat}\big(1- \Psi^{\flat\flat}(\iota_{A_1}(e))\big)\cap \gamma_{A_2}(A_2)\big).$$ 
\end{prop}

In fact, part (a) above is obvious, while part (b) follows from part (a) as well as  \eqref{eqt:actual-form-of-L-q}. 




\section{Irreducible ortho-representations of ortho-set}\label{sec:irred-diam-rep}


In this section, we will introduce the notion of irreducible ortho-rep\-resentations of the ortho-set $(\lsp{A}, \not\simeq_\bc)$ (see Definition \ref{defn:orth-sets}). 
We will also show that if $A$ has no $2$-dimensional irreducible $^*$-representation, then there is a bijection from the set of real (respectively, complex) unitary equivalence classes of 
irreducible ortho-representations of $(\lsp{A}, \not\simeq_\bc)$ to the set of unitary equivalence classes of irreducible $^*$-representations (respectively, irreducible Jordan $^*$-representations) of $A$.

\smnoind

Let us first recall the precise definition of ortho-sets from \cite{DN, Ng} (ortho-sets are also studied under the name ``orthogonality spaces'' in \cite{PV22,Vet}).

\begin{defn}\label{defn:orth-sets}
	Let $X$ be a set. 
If $\not\simeq$ is a binary relation on $X$ satisfying: 
	\begin{quote}
		for $x,y\in X$, $x\not\simeq y$ imply that $y\not\simeq x$ and $x$ is not equal to $y$, 
	\end{quote}
	then $\not\simeq$ is called a \emph{q-distinctness relation} and $(X,\not\simeq)$ is called an ortho-set. 
\end{defn}

If $\not\simeq$ coincides with the usual distinctness relation (namely, $\neq$), then $(X,\not\simeq)$ is just an ordinary set. 
In this respects, ortho-sets can be seen as ``generalized sets''. 
Obviously, $(\lsp{A}, \not\simeq_\bc)$ is an ortho-set.

\smnoind

Next, we recall the notion of ortho-representations from \cite[Definition 3.2(c)]{Ng}, and introduce the notion of irreducible ortho-representations.

\begin{defn}\label{defn:present}
Let $(X,\not\simeq)$ be an ortho-set. 
For $D\subseteq X$, we define 
$$D'\cap X:= \{y\in X: y\not\simeq x, \text{ for every }x\in D\}.$$

\smnoind 
(a) $D\subseteq X$ is said to be \emph{ortho-dense} in $X$ if $D'\cap X = \emptyset$. 

\smnoind
(b) A map $\mu:X\to \BP_{\CH}$ is called  an \emph{ortho-representation} of $(X, \not\simeq)$ (or simply, of $X$ when $\not\simeq$ is understood) 
on $\CH$ if it satisfies   (see Notation \ref{ntn:gen}(d))
\begin{itemize}
	\item if $x, y \in X$ with $x\not\simeq y$, then $\mu(x) \mu(y) = 0$;
	
	\item if $E\subseteq X$ is ortho-dense in $X$, then $\bigvee^{\BP_\CH} \mu(E) = 1$. 
\end{itemize}

\smnoind 
(c) For an ortho-representation  $\mu:X\to \BP_\CH$, we define $\mu^\mc:X\to \BP_{\overline\CH}$ as 
\begin{equation}\label{eqt:def-mu-c}
	\mu^\mc(x)\overline{\xi} := \overline{\mu(x)\xi}\qquad (x\in X;\xi\in \CH), 
\end{equation}
(here, $\overline{\CH}$ is the conjugate Hilbert space of $\CH$) and call it the \emph{conjugate} of $\mu$. 

\smnoind
(d) An ortho-representation $\mu: X\to \BP_{\CH}$ is said to be \emph{irreducible} if
$\CH\neq \{0\}$ and the (complex) $^*$-subalgebra generated by $\mu(X)$ is weak$^*$-dense in $\KB(\CH)$. 
\end{defn}




\begin{eg}\label{eg:del-irred}
(a) Let $(X,\not\simeq)$ be an ortho-set.
For each $x_0\in X$, we define $\delta_{x_0}:X \to \BP_\BC$ by 
$$\delta_{x_0}(x) := 
\begin{cases}
	1 & \text{when }\ x = x_0\\
	0 & \text{when }\ x\in X\setminus \{x_0\}. 
\end{cases}$$
Then $\delta_{x_0}$ is an ortho-representation of $X$ if and only if all ortho-dense subsets of $X$ contain $x_0$; which is the same as $y \not\simeq x_0$ for every $y\in X\setminus \{x_0\}$. 
In this case, $\delta_{x_0}$ is an irreducible ortho-representation of $X$.

\smnoind
(b) Let $A$ be a unital $C^*$-algebra and  $(\qsp{A}, \not\approx_2)$ be the ortho-set as in  \eqref{eqt:def-q-dist-qsp}.
Consider $\omega_0\in \qsp{A}$. 
By part (a) above, $\delta_{\omega_0}$ is an ortho-representation  of $\qsp{A}$ if and only if $\|\omega_0 - \chi\|_{A^*}= 2$ for every $\chi\in \qsp{A}\setminus \{\omega_0\}$, which is equivalent to $\omega_0$ being an algebra homomorphism from $A$ to $\BC$.

\smnoind
(c) Let $A$ be a unital $C^*$-algebra. 
Denote by $\qsc{A}$ the set of unital algebra homomorphisms from $A$ to $\BC$, and put
\begin{equation*}
\qpc{A}:= \big\{\bs_\omega: \omega\in \qsc{A} \big\} \subseteq \qp{A},
\end{equation*} 
where $\bs_\omega$ is the support of the pure state $\omega$. 
By part (b) above and Proposition \ref{prop:pure-st}, an element $e\in \qp{A}$ belongs to $\qpc{A}$ if and only if $ef=0$ for any $f\in \qp{A}\setminus \{e\}$; or equivalently, $\delta_e$ is an ortho-representation of $\qp{A}$. 
\end{eg}

Let $\CS\subseteq \BP_{A^{**}_\ba}\setminus \{0\}$. 
Then $\CS$ is an ortho-set with its q-distinctness relation being the orthogonality relation. 
We say that a subset $E\subseteq \CS$ is \emph{orthogonal} if every pair $p,q$ of distinct elements in $E$ are orthogonal. 

\begin{lem}\label{lem:ortho-rep}
Let $A$ be a unital $C^*$-algebra, and $\CS\subseteq \BP_{A^{**}_\ba}\setminus \{0\}$. 

\smnoind
(a)	If $1\in \CS$ and $\nu:\CS\to \BP_\CH$ is an ortho-representation, then $\nu(1) = 1$.

\smnoind
(b) If $\BP_{A^{**}_\ba}^{\min}\subseteq \CS$ and  $D\subseteq \CS$, then $D'\cap \CS = \emptyset$ if and only if $\bigvee D =1$ in $\BP_{A^{**}_\ba}$. 
\end{lem}

In fact, part (a) above follows from the fact that $\{1\}$ is ortho-dense in $\CS$, while part (b) is easy to verify, because  $\BP_{A^{**}_\ba}$ is an atomic lattice. 




\begin{prop}\label{prop:Dye+Uhlhorn}
Let $A$ be a unital $C^*$-algebra. 

\smnoind 
(a) If $\Phi:A^{**}_\ba\to \KB(\CH)$ is a normal unital Jordan $^*$-representation of $A^{**}_\ba$, then 
$\Phi|_{\BP_{A^{**}_\ba}^{\min}}$ is an ortho-representation of $\BP_{A^{**}_\ba}^{\min}$. 

\smnoind 
(b) Suppose that $A$ has no $2$-dimensional irreducible $^*$-representation. Then every ortho-representation $\mu$ of $\BP_{A^{**}_\ba}^{\min}$ extends uniquely to a normal unital Jordan $^*$-representation $\overline{\mu}$ of $A^{**}_\ba$.
\end{prop}
\begin{proof}
(a) As $\Phi|_{\BP_{A^{**}_\ba}}$ preserves orthogonality, this part follows from Lemma \ref{lem:ortho-rep}(b) (for $\CS =\BP_{A^{**}_\ba}^{\min}$) and Corollary \ref{cor:pres-sup}.

\smnoind 
(b) The uniqueness of the extension of $\mu$ to a normal unital Jordan $^*$-representation follows from the fact that the complex linear span of $\BP_{A^{**}_\ba}^{\min}$ is weak$^*$-dense in $A^{**}_\ba$. 

For the existence of the extension, let us define $\check{\mu}: \BP_{A^{**}_\ba}\setminus \{0\}\to \BP_\CH$ by 
\begin{equation*}\label{eqt:def-bar-mu}
	\check{\mu}(p) := {\bigvee}\, \mu\big(\Xi(p)\big)\in \BP_{\CH} \qquad (p\in \BP_{A^{**}_\ba}\setminus \{0\}),
\end{equation*}
where $\Xi(p):=\{e\in \qp{A}:e\leq p \}$ (see \eqref{eqt:def-Xi}). 

We first claim that $\check \mu$ is an ortho-representation of $\BP_{A^{**}_\ba}\setminus \{0\}$ satisfying 
\begin{equation}\label{eqt:1-q}
	\check \mu(1-q) = 1 - \check \mu(q)\qquad (q\in \BP_{A^{**}_\ba}\setminus \{0,1\}).
\end{equation} 
In fact, if $p,q\in \BP_{A^{**}_\ba}\setminus \{0\}$ with $pq=0$, then elements in $\Xi(p)$ and $\Xi(q)$ are orthogonal.
Therefore, 
\begin{equation}\label{eqt:orthog}
\check{\mu}(p)\check{\mu}(q) =0 \quad \text{when}\quad pq=0.
\end{equation}
On the other hand, pick any $D\subseteq \BP_{A^{**}_\ba}\setminus \{0\}$ with $D'\cap { \BP_{A^{**}_\ba}\setminus \{0\}} = \emptyset$. 
Since $\BP_{A^{**}_\ba}$ is an atomistic lattice, we learn from Lemma \ref{lem:ortho-rep}(b) that 
$${\bigvee} {\bigcup}_{p\in D} \Xi(p) = {\bigvee} D = 1,$$ 
and thus, $\big(\bigcup_{p\in D} \Xi(p)\big)'\cap {\BP_{A^{**}_\ba}^{\min}} = \emptyset$. 
As $\mu$ is an ortho-representation of $\BP_{A^{**}_\ba}^{\min}$, it follows from the definition of $\check\mu$ that
\begin{equation*}\label{eqt:bigvee-mu-S}
	1 = \bigvee \mu\Big({\bigcup}_{p\in D} \Xi(p)\Big) = {\bigvee}_{p\in D} \bigvee  \mu(\Xi(p)) = {\bigvee}_{p\in D} \check{\mu}(p).
\end{equation*}
Hence,  $\check \mu$ is an ortho-representation of $\BP_{A^{**}_\ba}\setminus \{0\}$. 
In particular, 
$$1 = \check \mu(q)  \vee \check \mu(1-q) = \check \mu(q)  + \check \mu(1-q)$$
(because $\{q, 1-q\}$ is an ortho-dense orthogonal subset of $\BP_{A^{**}_\ba}\setminus \{0\}$), 
and this gives  \eqref{eqt:1-q}.
These verified our first claim.

Next, let $E\subseteq \BP_{A^{**}_\ba}\setminus \{0\}$ be an orthogonal subset.   
We put $p_0:= \bigvee E$.
If $p_0 =1$, then $E$ is ortho-dense in $\BP_{A^{**}_\ba}\setminus \{0\}$ and our first claim gives  
$$\check \mu\big(\bigvee E\big) = \bigvee \check \mu(E).$$
If $p_0\neq 1$, then as
$$(E\cup \{1-p_0\})'\cap {\BP_{A^{**}_\ba}\setminus \{0\}}  =\emptyset,$$ 
our first claim gives $1 = \check \mu(1-p_0) \vee \bigvee \check \mu(E) = 1 - \check \mu(p_0) + \bigvee \check \mu(E).$ 
Thus,
\begin{equation}\label{eqt:sup-orth}
\check \mu\big(\bigvee E\big) = \bigvee \check \mu(E) \ \  \text{when $E\subseteq \BP_{A^{**}_\ba}\setminus \{0\}$ is orthogonal.}
\end{equation}

Let us also set $\check{\mu}(0) := 0$. 
Then Relations \eqref{eqt:orthog} and \eqref{eqt:sup-orth}  imply that for $p,q\in \BP_{A^{**}_\ba}$ with $p\bot q$, one has $\check{\mu}(p)\bot \check{\mu}(q)$ and 
$$\check{\mu}(p+q) = \check{\mu}(p\vee q) = \check{\mu}(p)\vee \check{\mu}(q) = \check{\mu}(p) + \check{\mu}(q).$$
Since $A$ has no $2$-dimensional irreducible $^*$-representation, we know that $A^{**}_\ba$ has no type $\I_2$ summand. 
Using the solution of the Mackey-Gleanson problem for atomic von Neumann algebra (see  \cite[Theorem 4.1]{Chr}), $\check{\mu}$ extends to a bounded complex linear map 
$$\overline{\mu}: A^{**}_\ba \to \KB(\CH)$$ 
satisfying $\overline{\mu}(1) = \check{\mu}(1) =  1$ (see Lemma \ref{lem:ortho-rep}(a)). 
If $x$ is a real linear combination of a finite orthogonal subset of $\BP_{A^{**}_\ba}\setminus \{0\}$, we learn from  \eqref{eqt:orthog}  that $\overline{\mu}(x^2) = \overline{\mu}(x)^2$. 
From this, one has 
$$\overline{\mu}(a)\in \KB(\CH)_\sa \quad \text{and} \quad \overline{\mu}(a^2) = \overline{\mu}(a)^2\qquad (a\in (A^{**}_\ba)_\sa).$$ 
This means that $\overline{\mu}$ is a Jordan $^*$-representation extending $\mu$. 
Furthermore, 
we know from \eqref{eqt:sup-orth} that 
for any normal positive linear functional $\omega\in \KB(\CH)_*^+$, the positive functional $\omega\circ \overline{\mu}$ is again normal (see e.g., \cite[Corollary III.3.11]{Take}).
In other words, the unital Jordan $^*$-representation $\overline{\mu}$ is normal. 
\end{proof}

The above tells us that the restriction map produces a bijection from normal unital Jordan $^*$-representations of $A^{**}_\ba$ onto ortho-representations of $\BP_{A^{**}_\ba}^{\min}$, when $A$ has no $2$-dimensional irreducible $^*$-representation. 

\smnoind

We will see in Example \ref{eg:quant-pt-ord-set}(c) below that the assumption of $A$ not having a  $2$-dimensional irreducible $^*$-representation in part (b) above cannot be dropped.




\begin{cor}\label{cor:irred-repn}
Let $A$ be a unital $C^*$-algebra and $\CH$ be a Hilbert  space.

\smnoind 
(a) If $\Irr(A;\CH)$ is as in Definition \ref{def:irred-Jord-st-rep}, then the assignment
\begin{equation*}\label{eqt:pi-circ}
\pi \mapsto \pi_\circ:=\ddot\pi|_{\qp{A}}
\end{equation*}
 (see Corollary \ref{cor:irred-Jord-rep}(c)) is an injection from $\Irr(A;\CH)$ to the set of irreducible ortho-representations of $\qp{A}$ on $\CH$. 
 
\smnoind 
(b) If $A$ has no $2$-dimensional irreducible $^*$-representation, then the assignment in part (a) above is bijective, and its inverse is  the assignment 
$$\mu \mapsto \pi^\mu :=\overline{\mu}|_A$$  
(see Proposition \ref{prop:Dye+Uhlhorn}(b)). 
\end{cor}
\begin{proof}
(a) Let $\pi\in \Irr(A;\CH)$. 
Proposition \ref{prop:Dye+Uhlhorn}(a) implies that  $\pi_\circ$ is an ortho-representation of $\qp{A}$. 
Since $\ddot \pi$ is surjective and the complex linear span of $\qp{A}$ is weak$^*$-dense in $A^{**}_\ba$, we see 
that $\pi_\circ$ is irreducible, and that the assignment $\pi \mapsto \pi_\circ$ is injective. 

\smnoind 
(b) Suppose that $\mu: \qp{A}\to \BP_\CH$ is an irreducible ortho-representation, and $\overline{\mu}: A^{**}_\ba\to \KB(\CH)$ is the normal unital Jordan $^*$-representation as in Proposition \ref{prop:Dye+Uhlhorn}(b).
The weak$^*$-density of the $^*$-subalgebra generated by $\mu(\qp{A})$ in $\KB(\CH)$ implies that the von Neumann subalgebra generated by $\overline{\mu}(A^{**}_\ba)$ is $\KB(\CH)$. 
This, together with the weak$^*$-density of $A$ in $A^{**}_\ba$, ensures that $\pi^\mu:=\overline{\mu}|_A$ is irreducible.
The equality 
$$\mu  = \pi^\mu_\circ; \quad \text{i.e., } \mu  =\ddot\pi^\mu|_{\qp{A}}$$ 
follows from  $\ddot \pi^\mu = \overline{\mu}$ (as $\overline{\mu}|_A =\pi^\mu=\ddot\pi^\mu|_A$ and $A$ is weak$^*$-dense in $A^{**}_\ba$). 
\end{proof}

\begin{defn}\label{defn:equiv}
Let $(X,\not\simeq)$ be an ortho-set. 
Two irreducible ortho-repre-sentations $\mu: X\to \BP_{\CH_\mu}$ and $\nu: X\to \BP_{\CH_\nu}$ are said to be \emph{complex unitarily equivalent} (respectively, \emph{real unitarily equivalent}) if there exists a complex linear (respectively, real linear) bijective isometry $U:\CH_\mu \to \CH_\nu$ with
$$\nu(x) = U\mu(x)U^{-1}\qquad (x\in X).$$ 
The complex (respectively, real) unitary equivalence class of $\mu$ will be denoted by $[\mu]^\BC$ (respectively, $[\mu]^\BR$), and the set of all such classes will be denoted by $\widehat{X}^\BC$ (respectively, $\widehat{X}^\BR$). 
In this case, the \emph{dimension} of $[\mu]^\BC$ (respectively, $[\mu]^\BR$) is defined to be the complex dimension of Hilbert space $\CH_\mu$.
\end{defn}

Consider the map $Q_X:\widehat{X}^\BC \to \widehat{X}^\BR$ defined by
\begin{equation}\label{eqt:def-Q}
	Q_X([\mu]^\BC) := [\mu]^\BR \qquad \big([\mu]^\BC\in \widehat{X}^\BC\big). 
\end{equation} 

\begin{ntn}\label{ntn:irred-Jord}
Given an irreducible Jordan $^*$-representation $\pi$ of $A$, we consider $[\pi]$ to be the class of Jordan $^*$-representations of $A$ on some Hilbert space that are unitarily equivalent to $\pi$. 

Denote by $\widetilde{A}$ and $\widehat{A}$ the set of unitary equivalence classes of irreducible Jordan $^*$-representations and the set  of unitary equivalence classes of  irreducible $^*$-representations of $A$, respectively. 
\end{ntn}


\begin{prop}\label{prop:irred-rep}
Let $A$ be a unital $C^*$-algebra. 
For each irreducible Jordan $^*$-representation $\pi$ of $A$, let $\pi_\circ$ be as in Corollary \ref{cor:irred-repn}(a). 

\smnoind 
(a) The assignment $[\pi]\mapsto [\pi_\circ]^\BR$ is an injection from $\widehat{A}$ to $\widehat{\qp{A}}^\BR$. 
If $A$ has no $2$-dimensional irreducible $^*$-representation, then this assignment is bijective. 

\smnoind 
(b) The assignment $[\pi]\mapsto [\pi_\circ]^\BC$ is an injection from $\widetilde{A}$ to $\widehat{\qp{A}}^\BC$. 
If $A$ has no $2$-dimensional irreducible $^*$-representation, then this assignment is bijective. 
\end{prop}
\begin{proof}
(a) Let us formally define   
$$\kappa_A([\pi]) := [\pi_\circ]^\BR \qquad ([\pi]\in \widehat{A}).$$ 
It is obvious that if two irreducible $^*$-representations of $A$ are unitarily equivalent, then the corresponding irreducible ortho-representations of $\BP_{A^{**}}^{\min}$ given by Corollary \ref{cor:irred-repn}(a) are real unitarily equivalent. 
Hence, $\kappa_A$ is well-defined. 

For the injectivity, let $\phi:A\to \KB(\CH_\phi)$ and $\psi:A\to \KB(\CH_\psi)$ be irreducible $^*$-representations of $A$ with $[\phi]\neq [\psi]$. 
We pick from each class $[\pi]\in \widehat{A}$, a representative $\pi:A\to \KB(\CH_\pi)$  such that the representatives for $[\phi]$ and $[\psi]$ are the given representations $\phi$ and $\psi$, respectively. 
Recall that 
$$A^{**}_\ba \cong {\bigoplus}^{\ell_\infty}_{[\pi]\in \widehat{A}}\, \KB(\CH_\pi)$$ 
and that the maps 
$\ddot \phi$ and $\ddot \psi$ as in Corollary \ref{cor:irred-Jord-rep}(c) are the truncation maps from $\bigoplus_{[\pi]\in \widehat{A}} \KB(\CH_\pi)$ to $\KB(\CH_\phi)$ and to $\KB(\CH_\psi)$, respectively. 
It then follows from $[\phi]\neq [\psi]$ that $\ddot \phi$ will vanish on $\BP_{\KB(\CH_\psi)}^{\min}\subseteq \BP_{A^{**}}^{\min}$. 
Hence, we conclude that $\phi_\circ = \ddot \phi|_{\BP_{A^{**}}^{\min}}$ cannot be real unitarily equivalent to $\psi_\circ$. 
This verifies the injectivity of $\kappa_A$.

Now, assume that $A$ has no $2$-dimensional irreducible $^*$-representation. 
To show the surjectivity of $\kappa_A$, we consider $\mu$ to be an irreducible ortho-representation of $\BP_{A^{**}}^{\min}$ on some Hilbert space $\CH$. 
Then one obtains from Corollary \ref{cor:irred-repn}(b) an element $\pi^\mu\in \Irr(A;\CH)$ with 
\begin{equation*}
\mu = \pi^\mu_\circ.
\end{equation*}
By  Corollary \ref{cor:irred-Jord-rep}(a), $\pi^\mu$ is either an irreducible  $^*$-representation or an irreducible $^*$-anti-representation. 
If $\pi^\mu$ is a $^*$-representation, then we have $[\mu]^\BR = \kappa_A([\pi^\mu])$. 
Otherwise, the map
$$\phi :=  (\pi^\mu)^\mc$$ 
is an irreducible $^*$-representation of $A$ (see Corollary \ref{cor:irred-Jord-rep}(b)).
If $U$ is the real linear bijective isometry from $\CH$ onto $\overline{\CH}$ with 
$\phi(a)(\overline{\xi}) = U\circ \pi^\mu(a^*)\circ U^{-1}(\overline{\xi})$ for every $a\in A$ and $\overline{\xi}\in \overline{\CH}$ (see \eqref{eqt:def-pi-c}), then 
$$\phi_\circ(p)  = \ddot\phi(p) = U \ddot\pi^\mu(p^*) U^{-1} =  U \pi^\mu_\circ(p) U^{-1} =  U \mu(p) U^{-1}\quad (p\in \BP_{A^{**}}^{\min}).$$
This means that $[\mu]^\BR = \kappa_A([\phi])$.

\smnoind 
(b) The well-definedness of $[\pi]\mapsto [\pi_\circ]^\BC$ follows from a similar argument as that of part (a) above.

For the injectivity, observe that if $\phi$ and $\psi$ are irreducible Jordan $^*$-representations of $A$ such that $\phi_\circ$ is complex unitarily equivalent to $\psi_\circ$, then the normal unital Jordan $^*$-representation $\ddot \phi$ is unitary equivalent to $\ddot \psi$, because the complex linear span of $\BP_{A^{**}}^{\min}$ is weak$^*$-dense in $A^{**}_\ba$. 

In the case of $A$ not having a $2$-dimensional irreducible $^*$-representation, the surjectivity of the assignment $[\pi]\mapsto [\pi_\circ]^\BC$ follows from a similar (but easier) argument as that of part (a) above.
\end{proof}



\begin{rem}\label{rem:real-quant-pt}
(a) Suppose that $A$ is a unital $C^*$-algebra that have no $2$-dimensional irreducible $^*$-representation. 
As in the proof of Proposition \ref{prop:irred-rep}(a), if we define a map $\rho_A: \widehat{\qp{A}}^\BR \to \widehat{A}$ as 
$$ \rho_A([\mu]^\BR):= \begin{cases}
[\pi^\mu] & \text{when $\pi^\mu$ a $^*$-homomorphism}\\
[(\pi^\mu)^\mc] & \text{otherwise},
\end{cases}$$
then it is the inverse of the bijection $[\pi]\mapsto [\pi_\circ]^\BR$ in  Proposition \ref{prop:irred-rep}(a).

\smnoind 
(b) Let $B$ be a unital $C^*$-algebra and $n\in \BN\setminus \{1,2\}$. 
Then $A:=\BM_n(B)$ will not have any $2$-dimensional non-degenerate $^*$-representation. 
One may then construct a bijection $\rho_A:\widehat{\qp{A}}^\BR \to \widehat{A}$ as in part (a) above. 
Using this, as well as  the canonical bijection between $\widehat{B}$ and $\widehat{A}$, 
we obtain, in a constructive way, a bijection from $\widehat{\qp{\BM_n(B)}}^\BR$ to $\widehat{B}$.	
\end{rem}

Proposition \ref{prop:irred-rep}(a) gives the following. 


\begin{cor}\label{cor:recover-atomic-part}
	Let $A$ be a unital $C^*$-algebra with no $2$-dimensional irreducible $^*$-representation. 
	Then $[\pi]\mapsto [\pi_\circ]^\BR$ restricts to a bijection from the set of non-zero one dimensional representations of $A$ to the set of one dimensional elements in  $\widehat{\qp{A}}^\BR$. 
\end{cor}


\begin{eg}\label{eg:quant-pt-ord-set}
(a) Under the notation as in Example \ref{eg:del-irred}(c), if $e\in \qpc{A}$ and $\omega\in \qsc{A}$ such that  $e=\bs_\omega$, then $\omega\in \Irr(A;\BC)$ and $\omega_\circ = \delta_e$ (see Example \ref{eg:del-irred}(a)). 

\smnoind 
(b) Let $Z$ be a compact Hausdorff space. 
By part (a) above  and Proposition \ref{prop:irred-rep}, we have 
	$$\widehat{\qp{C(Z) }}^\BR= \big\{[\delta_e]^\BR:e\in \qp{C(Z) }\big\} \ \  \text{and}\ \ \widehat{\qp{C(Z) }}^\BC= \big\{[\delta_e]^\BC:e\in \qp{C(Z) } \big\},$$
because irreducible Jordan $^*$-representations of $C(Z)$ are one dimensional.
Hence, the map $Q_{\qp{C(Z) }}:\widehat{\qp{C(Z) }}^\BC \to \widehat{\qp{C(Z) }}^\BR$ as in \eqref{eqt:def-Q} is bijective. 

Moreover, as in Example \ref{eg:Gel-sp}(a), one has 
$$\qp{C(Z)} = \{\Delta(z):z\in Z\}\subseteq \ell_\infty(Z).$$ 
Consequently, both $\widehat{\qp{C(Z) }}^\BR$ and $\widehat{\qp{C(Z) }}^\BC$ can be identified with $Z$, under this identification, $Q_{\qp{C(Z) }}$ is the identity map. 

\smnoind 
(c) Suppose that $\mu:\BP_{\BM_2}^{\min}\to \BP_{\BM_2}^{\min}$ is an arbitrary bijection satisfying
$$\mu(1-p) = 1 - \mu(p) \qquad (p\in \BP_{\BM_2}^{\min}).$$ 
Since $e\vee f =1$ for distinct elements $e,f\in \BP_{\BM_2}^{\min}$, we know that $E\subseteq \BP_{\BM_2}^{\min}$ is ortho-dense in $\BP_{\BM_2}^{\min}$ if and only if $E$ contains at least two elements. 
Therefore, $\mu$ is an ortho-representation  of $\BP_{\BM_2}^{\min}$ on $\BC^2$. 
Moreover, the equality $\mu (\BP_{\BM_2}^{\min}) = \BP_{\BM_2}^{\min}$ forces $\mu$ to be irreducible. 

Observe that there are infinitely many such bijections $\mu$ that are not complex unitarily equivalent. 
This means that Proposition \ref{prop:Dye+Uhlhorn}(b) and the surjectivity of Proposition \ref{prop:irred-rep} fail for $A=\BM_2$. 

\smnoind 
(d) Consider an integer $n\geq 3$.
Suppose that $\pi^0$ is the identity representation of $\BM_n$ on $\BC^n$. 
Proposition \ref{prop:irred-rep}(a) and Remark \ref{rem:real-quant-pt}(a) imply that 
$$\widehat{\BP_{\BM_n}^{\min}}^\BR= \big\{[\pi^0_\circ]^\BR\big\} \quad \text{as well as} \quad  \widehat{\BP_{\BM_n}^{\min}}^\BC= \big\{[\pi^0_\circ]^\BC, [(\pi^0)^\mc_\circ]^\BC\big\}.$$
In this case, $Q_{\BP_{\BM_n}^{\min}}: \widehat{\BP_{\BM_n}^{\min}}^\BC\to \widehat{\BP_{\BM_n}^{\min}}^\BR$ is the constant map. 
\end{eg}


\section{Hermitian atomic quantum-functions and the non-commutative Gelfand transform}\label{sec:def-Gel-transf}


In this section, we will introduce the notion of hermitian atomic quantum-functions on the ortho-set $(\lsp{A}, \not\simeq_\bc)$. 
We will also define the Gelfand ortho-representation  for $(\lsp{A}, \not\simeq_\bc)$ and the Gelfand transform for $A$. 

\smnoind

The following notation will be used from now on. 


\begin{ntn}\label{ntn:representative}
	Let $A$ be a unital $C^*$-algebra.  
	
	\smnoind 
	(a) We fix a representative $\phi$ for each class $[\phi]\in\widehat{A}$, and denote both $\CH_{[\phi]}$ and $\CH_\phi$ to be the underlying Hilbert space of $\phi$.
	In the case when elements in $[\phi]$ are one dimensional, we fix the representative $\phi$ such that $\CH_\phi = \BC$.
	
	Let $[\psi]\in \wti{A}\setminus \widehat{A}$, 
	and $\phi$ be the representative chosen as above for $[\psi^\mc]\in \widehat{A}$ (see Corollary \ref{cor:irred-Jord-rep}(b)). 
	Then $[\psi] = [\phi^\mc]$, and we fix $\phi^\mc$ to be the representative of $[\psi]$. 
	Moreover, we set both $\CH_{[\psi]}$ and $\CH_\psi$ to be $\overline{\CH_\phi}$. 
	
	\smnoind 
	(b) Let $[\mu]^\BC\in  \widehat{\qp{A}}^\BC$. 
	Suppose that $[\mu]^\BC \in \big\{[\pi_\circ]^\BC: [\pi]\in \wti{A} \big\}$. 
	The  injectivity of the assignment in Proposition \ref{prop:irred-rep}(b) produces a unique element $[\pi^\mu]\in \wti{A}$ with $[\mu]^\BC = [\pi^\mu_\circ]^\BC$. 
	If $\pi^\mu$ is the representative of the class $[\pi^\mu]$ as chosen in  part (a) above, then we 
	use $\pi^\mu_\circ$ as the representative of the class $[\mu]^\BC$, and set both $\CH_{[\mu]^\BC}$ and $\CH_\mu$ to be the Hilbert space $\CH_{\pi^\mu}$.

	If $[\mu]^\BC \notin \big\{[\pi_\circ]^\BC: [\pi]\in \wti{A} \big\}$ (note that $A$ might have $2$-dimensional irreducible $^*$-representations), then we pick an arbitrary representative $\mu$ for $[\mu]^\BC$, and denote both $\CH_{[\mu]^\BC}$ and $\CH_\mu$ to be the underlying Hilbert space of $\mu$.  
	
	\smnoind 
	(c) We may sometimes replace the symbols $[\mu]^\BC$ or $[\pi]$ with their representatives chosen as above; i.e., we may write, $\mu\in \widehat{\qp{A}}^\BC$ and  $\pi\in \wti{A}$. 
	
	\smnoind 
	(d) 	
	For $e\in \qp{A}$, let $\omega_e$ be the unique pure state in $\qsp{A}$ with $e$ being its support projection; i.e.,  $e = \bs_{\omega_e}$ (see Proposition \ref{prop:pure-st}). 
	Denote by $\phi^e$ the GNS representation of $\omega_e$, and by $\pi^e$ the representative of the class $[\phi^e]\in \widehat{A}$ as fixed in part (a) above. 
\end{ntn} 

\begin{ntn}
Let $(X,\not\simeq)$ be an ortho-set. 

\smnoind
(a) Let $[\mu]^\BC\in \widehat{X}^\BC$. 
When $X = \qp{A}$ for a unital $C^*$-algebra $A$, we consider the representative $\mu$ and the Hilbert space $\CH_\mu$ as in Notation \ref{ntn:representative}(b). 
When $X$ is not of the form $\qp{A}$,  we fix a representative $\mu$ for $[\mu]^\BC$ and denote by $\CH_\mu$ the underlying Hilbert space for $\mu$ such that when elements in $[\mu]^\BC$ are one dimensional, one has $\CH_\mu = \BC$.

\smnoind
(b) As in Notation \ref{ntn:representative}(c), we may write $\mu\in \widehat{X}^\BC$ instead of $[\mu]^\BC\in \widehat{X}^\BC$.

\smnoind
(c) For $x\in X$, we put 
\begin{equation*}\label{eqt:def-widehat-x}
	\widehat{X}^\BR(x):=\big\{[\mu]^\BR\in \widehat{X}^\BR: \mu(x)\neq 0\big\}\ \ \text{and}\ \ \widehat{X}^\BC(x):=\big\{[\mu]^\BC\in \widehat{X}^\BC: \mu(x)\neq 0\big\}.
\end{equation*}
The latter produces an assignment of bundles of Hilbert spaces over $X$:
\begin{equation}\label{eqt:assig-Hil}
	x\mapsto {\bigcup}_{\mu\in \widehat{X}^\BC(x)} \CH_\mu,
\end{equation}
\end{ntn}

Notice that it is possible to have $\widehat{X}^\BC(x)\cap \widehat{X}^\BC(y)\neq \emptyset$ for different elements $x$ and $y$ in $X$.  

\smnoind

Similar to the usual quantization philosophy, an atomic quantum-function is thought to be an operator-valued map on $X$.
It is important to decide what ``operator-values'' an atomic quantum-function may take. 
We propose that the values of a ``hermitian atomic quantum-function'' at $x\in X$ is an operator belonging to ${\bigoplus}_{\mu\in \widehat{X}^\BC(x)}^{\ell_\infty} \KB(\CH_\mu)_\sa$.


\begin{defn}\label{defn:Gelf-ortho-rep}
Let $(X,\not\simeq)$ be an ortho-set.  

\smnoind 
(a) A \emph{hermitian atomic quantum-function} on  $X$ is an assignment
$$h: x \mapsto h(x) \in {\bigoplus}_{\mu\in \widehat{X}^\BC(x)}^{\ell_\infty} \KB(\CH_\mu)_\sa.$$
In this respect, self-adjoint elements in the von Neumann algebra
\begin{equation}\label{eqt:def-l-infty-q}
	\ell^\mq_\infty(X) := {\bigoplus}^{\ell_\infty}_{x\in X}{\bigoplus}_{\mu\in \widehat{X}^\BC(x)}^{\ell_\infty} \KB(\CH_\mu)
\end{equation}
are called \emph{bounded hermitian atomic quantum-functions} on $X$. 

\smnoind 
(b) The  map  $\theta^X:X\to \ell^\mq_\infty\big(X\big)$
defined by 
\begin{equation}\label{eqt:def-Gel-diam-rep}
	\theta^{X}(y):= \big(\mu(y)\big)_{\mu\in \widehat{X}^\BC(x); x\in X}\in \BP_{\ell^\mq_\infty(X)} \qquad (y \in X)
\end{equation}
is called the \emph{Gelfand ortho-representation} of $(X,\not\simeq)$.

\smnoind
(c) For an irreducible ortho-representation $\nu$ of $(X,\not\simeq)$, 
the \emph{symmetrization}  
$\nu^\ms: X\to \BP_{{\bigoplus}^{\ell^\infty}_{\mu\in Q_X^{-1}([\nu]^\BR)}\KB( \CH_\mu)}$ of $\nu$ is defined as  
\begin{equation}\label{eqt:def-nu-sat}
	\nu^\ms(x) := \big(\mu(x)\big)_{\mu\in Q_X^{-1}([\nu]^\BR)} \qquad (x\in X).
\end{equation}
\end{defn}

Note that if one chooses another representative for each class $[\mu]^\BC$ in $\widehat{X}^\BC$, then the resulting von Neumann algebras as in \eqref{eqt:def-l-infty-q} are canonically $^*$-isomorphic, and the resulting Gelfand ortho-representations can be identified with each other, under this canonical $^*$-isomorphism. 
Moreover, under difference choices of  representatives for classes in $\widehat{X}^\BC$, the resulting symmetrizations of an irreducible ortho-representation are also unitarily equivalent in the canonical way.  

\smnoind

Obviously, the Gelfand ortho-representation $\theta^X$ is an ortho-repre\-sentation of $(X, \not\simeq)$ on the Hilbert space ${\bigoplus}_{x\in X}{\bigoplus}_{\mu\in \widehat{X}^\BC(x)} \CH_\mu$. 
Moreover, the symmetrization of $\nu$ is an ortho-representation of $(X, \not\simeq)$ on the Hilbert space ${\bigoplus}_{\mu\in Q_X^{-1}([\nu]^\BR)} \CH_\mu$.


\begin{eg}\label{eg:Q-comm}
(a) Suppose that $Z$ is a compact Hausdorff space, and that $\Delta:Z\to \qp{C(Z)}$ is the bijection 
as in Example \ref{eg:Gel-sp}(a).  
Then Example \ref{eg:quant-pt-ord-set}(b) tells us that  $\widehat{\qp{C(Z)}}^\BC= \Big\{\delta_{\Delta(z)}:z\in Z \Big\}$.  
	Obviously, 
	$$\widehat{\qp{C(Z)}}^\BC\big(\Delta(z)\big) = \big\{\delta_{\Delta(z)}\big\}\qquad (z\in Z),$$ 
	and $z\mapsto [\delta_{\Delta(z)}]^\BC$ is a bijection from $Z$ onto $\widehat{\qp{C(Z)}}^\BC$.
	These allow us to make the identification  
	\begin{equation*}\label{eqt:ell-q-inf-C(Z)}
	\ell^\mq_\infty\big(\qp{C(Z)}\big)\cong \ell_\infty(Z)
	\end{equation*}
	via  the $^*$-isomorphism $\tilde{\Delta}: \ell_\infty(Z)\to  \ell^\mq_\infty\big(\qp{C(Z)}\big)$ as follows:   
	\begin{equation}\label{eqt:ell(Z)}
	\tilde{\Delta}: h \mapsto \big(h(z)\big)_{\delta_{\Delta(z)}\in \widehat{\qp{C(Z)}}^\BC}.
	\end{equation}
	Moreover, bounded hermitian atomic quantum-functions on the ortho-set $(\qp{C(Z)}, \bot)$ can be identified with bounded real-valued functions on $Z$. 
	The Gelfand ortho-representation  
	$$\theta^{\qp{C(Z)}}: \qp{C(Z)}\to \ell_\infty^\mq(\qp{C(Z)})$$ 
	can be identified, via $\Delta$ and $\tilde{\Delta}$, with the map $z\in Z\mapsto \Delta(z)\in \BP_{\ell_\infty(Z)}$.  

\smnoind 
(b) One has $\widehat{\BP_{\BM_2}^{\min}}^\BC(e) = \widehat{\BP_{\BM_2}^{\min}}^\BC$ for every $e\in \BP_{\BM_2}^{\min}$.  
In fact, suppose on the contrary that there exist an element $e\in \BP_{\BM_2}^{\min}$ and an irreducible ortho-repre\-sentation  $\mu:\BP_{\BM_2}^{\min}\to \BP_\CH$ with $\mu(e) = 0$. 
Since every subset of $\BP_{\BM_2}^{\min}$ with more than one elements is ortho-dense in $\BP_{\BM_2}^{\min}$ (see Example \ref{eg:quant-pt-ord-set}(c)) and $\mu$ is an ortho-representation, we know that $\mu(f) = 1$ whenever $f\in \BP_{\BM_2}^{\min}\setminus \{e\}$ (since $\mu(f)\vee \mu(e) = 1$). 
However, for each $f\in \BP_{\BM_2}^{\min}\setminus \{e, 1-e\}$, one has $1-f\in \BP_{\BM_2}^{\min}\setminus \{e\}$ and the fact that $\mu(f) = 1 = \mu(1-f)$ will contradicts $\mu$ being an ortho-representation. 

\smnoind 
(c) For $f\in \BP_{\BM_2}^{\min}$, we set $\Phi_0(f):=  \big(\mu(f)\big)_{\mu\in \widehat{\BP_{\BM_2}^{\min}}^\BC}$ as well as 
\begin{equation}\label{eqt:def-Phi-0}
\Phi_e(f) := \big(\mu(f)\big)_{\mu\in \widehat{\BP_{\BM_2}^{\min}}^\BC(e)} \qquad  (e\in \BP_{\BM_2}^{\min}).
\end{equation}
Then $\theta^{\BP_{\BM_2}^{\min}}(f) = \big(\Phi_e(f)\big)_{e\in \BP_{\BM_2}^{\min}}$ and part (b) above tells us that 
$$\theta^{\BP_{\BM_2}^{\min}}(f) = \big(\Phi_0(f)\big)_{e\in \BP_{\BM_2}^{\min}}.$$
In other words, $\theta^{\BP_{\BM_2}^{\min}}(f)$ is a non-trivial dilation of $\Phi_0(f)$.
\end{eg}


In the case when $A$ has no $2$-dimensional irreducible $^*$-representation, we have seen in Proposition \ref{prop:Dye+Uhlhorn}(b) that the Gelfand ortho-representation  $\theta^{\qp{A}}$ of $(\qp{A},\bot)$ extends uniquely to a normal unital Jordan $^*$-representation of $A^{**}_\ba$. 
We will show in Proposition  \ref{prop:Gelf-tran}(b) below that the restriction of this extension to $A$ coincides with the Gelfand transform $\Theta_A$ of $A$, which will be defined in Definition \ref{defn:sym-GNS}. 
Before introducing this notion, let us first give some preparation.



\smnoind


Since $\omega\mapsto \bs_\omega$ is a bijection from the set of pure states of $A$ onto $\qp{A}$ (see Proposition \ref{prop:pure-st}), we have
\begin{equation}\label{eqt:surj-pi-e}
	\widehat{A} = \big\{[\pi^e]: e\in \qp{A} \big\} 
\end{equation}
(see Notation \ref{ntn:representative}(d)), although $e\mapsto [\pi^e]$ may  not be injective, in general.

\smnoind

Let $\pi:A\to \KB(\CH)$ be a Jordan $^*$-representation that can be extended to a normal unital Jordan $^*$-representation $\ddot \pi: A^{**}_\ba \to \KB(\CH)$ (see Remark \ref{rem:atomic}(b)).
	If we set  
\begin{equation}\label{eqt:pi-circ}
\pi_\circ:=\ddot\pi|_{\qp{A}}: \qp{A} \to \BP_\CH,  
\end{equation}
then $\pi_\circ$ is an ortho-representation (by Proposition \ref{prop:Dye+Uhlhorn}(a)) and 
one has (see \eqref{eqt:def-pi-c} and \eqref{eqt:def-mu-c}) 
\begin{equation}\label{eqt:equal-bullet}
(\pi^\mc)_\circ = 	(\pi_\circ)^\mc, 
\end{equation}
because $p^* = p$ for every $p\in \BP_\CH$.

\begin{lem}\label{lem:Q-Omega-B}
	Let  $A$ be a unital $C^*$-algebra without $2$-dimensional irreducible $^*$-representation.

	\smnoind 
	(a) Suppose that $\mu$ is an irreducible ortho-representation of $\qp{A}$. 
	Then 
	$$Q_\qp{A}^{-1}([\mu]^\BR) = \big\{[\mu]^\BC , [\mu^\mc]^\BC\big\}$$ 
	(see \eqref{eqt:def-Q}).
	Moreover, $[\mu]^\BC = [\mu^\mc]^\BC$ if and only if $\mu$ is one dimensional. 
		
	\smnoind 
	(b) Suppose that $e\in \qp{A}$ and $\pi^e$ is as in Notation \ref{ntn:representative}(d). 
Then 
$$\widehat{\qp{A}}^\BR(e) = \big\{[\pi^e_\circ]^\BR\big\}\quad \text{and} \quad \widehat{\qp{A}}^\BC(e) = \big\{[\pi^e_\circ]^\BC, [(\pi^e_\circ)^\mc]^\BC\big\}.$$
Moreover, $[\pi^e_\circ]^\BC = [(\pi^e_\circ)^\mc]^\BC$ if and only if $e\in \qpc{A}$ (see Example \ref{eg:del-irred}(c)). 
\end{lem}
\begin{proof}
	(a) Using Proposition \ref{prop:irred-rep}, one may transform $Q_\qp{A}$ into a surjection $Q_A:\wti{A}\to \widehat{A}$. 
	Let us first show that 
\begin{equation}\label{eqt:Q-inv}
	Q_A^{-1}([\phi]) = \{[\phi], [\phi^\mc] \} \qquad ([\phi]\in \widehat{A}). 
\end{equation}
    Indeed, let $[\pi]\in \wti{A}$, and denote $[\psi] := Q_A([\pi])$. 
	Then the definition of $Q_\qp{A}$ and Proposition \ref{prop:irred-rep} imply that $[\psi]$ is the unique element in  $\widehat{A}$ satisfying 
	$$[\pi_\circ]^\BR = [\psi_\circ]^\BR.$$ 
	Thus, if $[\pi]\in \widehat{A}$, then 
	$Q_A([\pi]) = [\pi].$ 
	On the other hand, if $[\pi]\in \wti{A}\setminus \widehat{A}$, then  
	$Q_A([\pi]) =[\pi^\mc]$ 
	(see Corollary \ref{cor:irred-Jord-rep}(b)).
This verifies \eqref{eqt:Q-inv}. 

Now, if $\mu$ is an ortho-representation  of $\qp{A}$, then Proposition \ref{prop:irred-rep}(a) gives  $[\phi^\mu]\in \widehat{A}$ with $[\phi^\mu_\circ]^\BR = [\mu]^\BR$, and it follows from  \eqref{eqt:Q-inv} and \eqref{eqt:equal-bullet} that 
	$$Q_\qp{A}^{-1}([\mu]^\BR) = \big\{[\mu]^\BC , [\mu^\mc]^\BC\big\}.$$ 

The second claim follows from the fact that $(\phi^\mu)^\mc$ is unitarily equivalent to  $\phi^\mu$ if and only if the Hilbert space $\CH_{\phi^\mu}$ is one dimensional. 
	
	\smnoind 
	(b) Let $\omega_e$ and $\phi^e$ be as in Notation \ref{ntn:representative}(d). 
	For an irreducible Jordan $^*$-representation $\pi:A\to \KB(\CH)$, one has 
	\begin{equation*}\label{eqt:non-zero}
		\pi_\circ(e) \neq 0\qquad \text{if and only if} \qquad \ddot\pi(\bs_{\omega_e}) =\ddot\pi(e)\neq 0.
	\end{equation*}
	Since 
	$\big\{[\pi]\in \widehat{A}: \ddot \pi(\bs_{\omega_e})\neq 0\big\} = \big\{[\phi^e]\big\} = \big\{[\pi^e]\big\},$
	we know from Proposition \ref{prop:irred-rep}(a) that $\widehat{\qp{A}}^\BR(e) = \big\{[\pi^e_\circ]^\BR\big\}$.
    The first claim of part (a) above then gives   
    $$\widehat{\qp{A}}^\BC(e) = Q_\qp{A}^{-1}\big(\widehat{\qp{A}}^\BR(e)\big) =  \big\{[\pi^e_\circ]^\BC, [(\pi^e_\circ)^\mc]^\BC\big\}.$$
    The second claim in part (b) follows from the second claim in part (a).
\end{proof}



\begin{defn}\label{defn:sym-GNS}
Let  $A$ be a unital $C^*$-algebra. 

\smnoind
(a) Suppose that $e\in \qp{A}$ and $\pi^e$ is as in Notation \ref{ntn:representative}(d). 
	Consider the subset $\qpc{A}\subseteq \qp{A}$ as in Example \ref{eg:del-irred}(c). 
	We put 
    \begin{equation}\label{eqt:def-H-s}
		\CH_{\pi^e_\ms}:= \begin{cases}
            \CH_{\pi^e} \oplus \overline{\CH_{\pi^e}} &\ \text{when $e\notin \qpc{A}$}\\
            \BC &\ \text{when $e\in  \qpc{A}$} 
        \end{cases}.
	\end{equation}
 Define a Jordan $^*$-representation 
	$\pi^e_\ms : A\to \KB(\CH_{\pi^e_\ms})$ as follows:  
    \begin{equation}\label{eqt:def-pi-omega-d}
        \pi^e_\ms(a):= \begin{cases}
                \big (\pi^e(a), (\pi^e)^\mc(a)\big) &\ \text{when $e\notin  \qpc{A}$}\\
\pi^e(a) & \ \text{when $e\in  \qpc{A}$}
        \end{cases}
        \qquad (a\in A).
    \end{equation}
 	We call $\pi^e_\ms$ the \emph{symmetrized GNS representation} associated with $e\in \qp{A}$. 

\smnoind
(b) The Jordan $^*$-homomorphism $\Theta_A: A\to {\bigoplus}_{e\in \qp{A}} \KB(\CH_{\pi^e_\ms})$ given by 
\begin{equation}\label{eqt:def-Theta}
	\Theta_A(a) := \big(\pi^e_\ms(a)\big)_{e\in \qp{A}} \qquad (a\in A).
\end{equation}
is called the \emph{Gelfand transform} for the $C^*$-algebra $A$. 
\end{defn}


\begin{rem}\label{rem:symm}
Suppose that $A$ is a unital $C^*$-algebra having no $2$-dimensional irreducible $^*$-representation, and $e\in \qp{A}$.

\smnoind
(a) The Jordan $^*$-representation $\pi^e_\ms$ as in \eqref{eqt:def-H-s} and \eqref{eqt:def-pi-omega-d} extends to the normal unital Jordan $^*$-homomorphism $\ddot\pi^e_\ms$ from $A^{**}_\ba$ to either $\KB(\CH_{\pi^e})\oplus \KB(\overline{\CH_{\pi^e}})$ or $\BC$:  
	$$\ddot\pi^e_\ms(x) = \begin{cases}
		\big (\ddot\pi^e(x), (\ddot\pi^e)^\mc(x)\big) &\ \text{when $e\notin  \qpc{A}$}\\
		\ddot\pi^e(x) & \ \text{when $e\in  \qpc{A}$}
	\end{cases}
	\qquad (x\in A^{**}_\ba).$$
	
\smnoind
(b) As in Notation \ref{ntn:representative}, one has $\CH_{[\pi^e_\circ]^\BC} = \CH_{[(\pi^e_\circ)^\mc]^\BC} = \BC$ if $e\in \qpc{A}$, and 
	$$\CH_{[\pi^e_\circ]^\BC} = \CH_{\pi^e}\quad \text{as well as} \quad \CH_{[(\pi^e_\circ)^\mc]^\BC} = \overline{\CH_{\pi^e}} \quad \text{if} \quad e\notin \qpc{A}.$$ 
Therefore, Lemma \ref{lem:Q-Omega-B}(b) implies
	\begin{equation}\label{eqt:range-Gel-tran-equal}
		{\bigoplus}_{\mu\in \widehat{\qp{A}}^\BC(e)}^{\ell_\infty} \KB(\CH_\mu)= \begin{cases}
			\KB(\CH_{\pi^e})\oplus \KB(\overline{\CH_{\pi^e}}) &\ \text{if $e\notin  \qpc{A}$}  \\
			\BC & \ \text{if  $e\in  \qpc{A}$}
		\end{cases}.
	\end{equation}
	Hence, by Lemma \ref{lem:Q-Omega-B}(a), we may regard $\pi^e_\ms$ as a map from  $A$ to 
	$${\bigoplus}^{\ell_\infty}_{\mu\in \widehat{\qp{A}}^\BC(e)}\KB(\CH_\mu) = {\bigoplus}^{\ell_\infty}_{\mu\in Q_{\qp{A}}^{-1}(\widehat{\qp{A}}^\BR(e))}\KB(\CH_\mu).$$

\smnoind
(c) By parts  (a) and (b) above, together with Lemma \ref{lem:Q-Omega-B}(a) and \eqref{eqt:pi-circ}, 
\begin{equation}\label{eqt:bull-ms}
	\ddot\pi^e_\ms(f) = \big(\mu(f)\big)_{\mu\in \{\pi^e_\circ, ((\pi^e)^\mc)_\circ\}}  \qquad (f\in \qp{A}). 
\end{equation}

\smnoind
(d) We then see from \eqref{eqt:def-l-infty-q}, \eqref{eqt:range-Gel-tran-equal} and \eqref{eqt:def-H-s} that 
\begin{align}
	\ell^\mq_\infty\big(\qp{A}\big) 
	& = \Big({\bigoplus}^{\ell_\infty}_{e\in \qp{A}\setminus \qpc{A}}\KB(\CH_{\pi^e})\oplus \KB(\overline{\CH_{\pi^e}})\Big)\oplus \ell_\infty\big(\qpc{A}\big)  \label{eqt:iden-l-q-inf-1}\\
	& \subseteq {\bigoplus}^{\ell_\infty}_{e\in \qp{A}}\KB(\CH_{\pi^e_\ms}).  \label{eqt:iden-l-q-inf-2}
\end{align}

\smnoind
(e) By parts (c) and (d) above, we will regard  
$\Theta_A$ as a Jordan $^*$-homomor\-phism from $A$ to $\ell^\mq_\infty\big(\qp{A}\big)$.  
\end{rem}








\begin{eg}\label{eg:Gel-trans}
	Suppose that $A=C(Z)$ for a compact Hausdorff space $Z$. 
As in Example \ref{eg:Q-comm}(a), one has 
$$\qp{A} = \big\{\Delta(z):z\in Z\big\} = \qpc{A}.$$
For each $\Delta(z)\in \qp{A}$, if $\omega_{\Delta(z)}$ and $\pi^{\Delta(z)}$ are as in Notation \ref{ntn:representative}(d), then 
$$\pi^{\Delta(z)}(a) = \omega_{\Delta(z)}(a) = a(z) \qquad (a\in A).$$
Therefore, the Gelfand transform as given by \eqref{eqt:def-Theta} becomes 
$$\Theta_A(a) = \big(a(z)\big)_{\Delta(z)\in \qp{A}}\in \ell^\mq_\infty(\qp{A}) \qquad (a\in A).$$
On the other hand, it is well-known that the map $\tau:Z\to \qsp{A}$ defined by 
$$\tau(z):= \omega_{\Delta(z)} \qquad (z\in Z)$$ 
is a homeomorphism.
This produces a $^*$-isomorphism  $\check \tau:C\big(\qsp{A}\big)\to C(Z)$.
If $\tilde \Delta: \ell_\infty(Z)\to \ell^\mq_\infty\big(\qp{A}\big)$ is 
the  $^*$-isomorphism as in \eqref{eqt:ell(Z)}, then 
$$\check \tau^{-1} \circ \tilde \Delta^{-1} \circ \Theta_A: A\to C\big(\qsp{A}\big)$$
is the usual Gelfand transform for the commutative $C^*$-algebra $A$. 
\end{eg}


\begin{prop}\label{prop:Gelf-tran}
Let $A$ be a unital $C^*$-algebra without $2$-dimensional irreducible $^*$-representation. 
Let $\theta^{\qp{A}}$ and $\Theta_A$ be as in \eqref{eqt:def-Gel-diam-rep} and \eqref{eqt:def-Theta}. 

\smnoind 
(a) $\theta^{\qp{A}}(f) = \big(\ddot\pi^e_\ms(f)\big)_{e\in \qp{A}}$ for each $f\in \qp{A}$. 

\smnoind 
(b) $\Theta_A$ is injective and it extends (uniquely) to a normal unital Jordan $^*$-homomorphism $\ddot\Theta_A: A^{**}_\ba \to \ell^\mq_\infty(\qp{A})$ that satisfies  $\ddot\Theta_A|_{\BP_{A^{**}}^{\min}} = \theta^{\qp{A}}$.
\end{prop}
\begin{proof}
(a) By \eqref{eqt:def-Gel-diam-rep}, Lemma \ref{lem:Q-Omega-B}(b), as well as \eqref{eqt:equal-bullet} and \eqref{eqt:bull-ms}, we have 
\begin{align*}\label{eqt:ref-Gel-diam-rep}
	\theta^{\qp{A}}(f)
	& = \big(\mu(f)\big)_{\mu\in \widehat{\qp{A}}^\BC(e); e\in \qp{A}}\\
	& = \big(\mu(f)\big)_{\mu\in \{\pi^e_\circ, (\pi^e_\circ)^\mc\}; e\in \qp{A}}
	= \big(\ddot\pi^e_\ms(f)\big)_{e\in \qp{A}}.
\end{align*}

\smnoind 
(b) For the injectivity of $\Theta_A$,  if $b\in A$ satisfying $\Theta_A(b) = 0$, then $\pi^e(b) = 0$ for all $e\in \qp{A}$ (see \eqref{eqt:def-pi-omega-d}), which produces $b=0$, because of \eqref{eqt:surj-pi-e}.  
Moreover, parts (a) and (e) Remark \ref{rem:symm} give a normal unital Jordan $^*$-homomorphism 
\begin{equation}\label{eqt:def-ddot-Theta}
\ddot\Theta_A:= {\bigoplus}_{e\in \qp{A}} \ddot\pi^e_\ms: A^{**}_\ba \to \ell^\mq_\infty(\qp{A})
\end{equation}
extending $\Theta_A$. 
The uniqueness of $\ddot\Theta_A$ follows from the weak$^*$-density of $A$ in $A^{**}_\ba$. 
Finally, the equality $\theta^{\qp{A}} = \ddot\Theta_A|_{\BP_{A^{**}}^{\min}}$ follows from part (a) above. 
\end{proof}




\section{A non-commutative Gelfand theorem}\label{sec:mor=st-homo}


All our discussions in Sections \ref{sec:irred-diam-rep} and \ref{sec:def-Gel-transf} above depend on the ortho-set $(\lsp{A}, \not\simeq_\bc)$ alone. 
In this section, we will introduce and study a notion of continuity for bounded hermitian atomic quantum-functions with respects to the Zariski semi-topology $\CT^A$. 

\smnoind

In the case when a unital $C^*$-algebra $A$ have no $2$-dimensional irreducible $^*$-representation, we verify that elements in $\Theta_A(A_\sa)$ are precisely bounded hermitian atomic quantum-functions on $(\lsp{A}, \not\simeq_\bc)$ that are continuous with respects to the Zariski semi-topology.
This is an analogue of the Gelfand theorem for unital $C^*$-algebras having  no $2$-dimensional irreducible $^*$-representation. 

\smnoind

Let us first give the definition for a general semi-topology. 

\begin{defn}\label{defn:orth-top}
	Let $X$ be a set. 
A \emph{semi-topology} $\CT$ on $X$ is a collection of subsets of $X$ such that $\emptyset, X\in \CT$ and $\CT$ is closed under arbitrary intersections.
\end{defn}



For an ortho-repre\-sentation  $\mu:X\to \BP_\CH$ of an ortho-set $(X,\not\simeq)$ and a subset $D\subseteq X$, we put (see Notation \ref{ntn:gen}(d))
\begin{equation}\label{eqt:def-wti-mu}
\wti{\mu}(D) := \bigvee \mu(D)\in \BP_\CH.
\end{equation}
Suppose that $\CT$ is a semi-topology on $(X,\not\simeq)$. 
If $\theta^X$ is the Gelfand ortho-representation as in \eqref{eqt:def-Gel-diam-rep}, then we set (see \eqref{eqt:def-l-infty-q})
\begin{equation}\label{eqt:def-check-CC}
\check\CT : = \wti{\theta^X}(\CT) = \Big\{\big(\wti{\mu}(C)\big)_{\mu\in \widehat{X}^\BC(x); x\in X} \in \BP_{\ell^\mq_\infty(X)}: C\in \CT\Big\}. 
\end{equation}
 

\begin{defn}\label{defn:q-cont-func}
(a) Let $M$ be a von Neumann algebra and $\CE\subseteq \BP_M$. 
We say that $x\in M_\sa$ is \emph{$\CE$-compatible} if the functional calculus $\bo_F(x)$ with respect to the indicator function $\bo_F$ of every closed subset $F\subseteq \BR$ belongs to $\CE$. 
We use $M_\sa^\CE$ to denote the set of  all $\CE$-compatible self-adjoint elements. 

\smnoind 
(b) Let $\CT$ be a semi-topology on an ortho-set $(X,\not\simeq)$. 
A bounded hermitian atomic quantum-function in $\ell^\mq_\infty(X)_\sa$, is said to be \emph{$\CT$-continuous} if it is $\check\CT$-compatible.
Denote 
$$C^\mq_b(X, \CT, \not\simeq)_\sa, \quad \text{or simply} \quad C^\mq_b(X)_\sa,$$
to be the set of $\check\CT$-continuous bounded hermitian atomic quantum-func\-tions (i.e., $C^\mq_b(X, \CT, \not\simeq)_\sa = \ell^\mq_\infty\big(X\big)_\sa^{\check\CT}$ ). 
\end{defn}





\begin{eg}\label{eg:C-st-X}
	(a)	Let $A = C(Z)$ for a compact Hausdorff space $Z$.  
	Consider the $^*$-isomorphism $\tilde \Delta: \ell_\infty(Z)\to \ell^\mq_\infty\big(\qp{A}\big)$ as given by \eqref{eqt:ell(Z)}.
	If $\Delta:X\to \qp{A}$ is the bijection  as in Example \ref{eg:Gel-sp}(a), then (see \eqref{eqt:CC-A-comm}) 
$$\CC^A  = \big\{\Delta(C): C\subseteq Z\text{ is a closed subset} \big\}.$$	
It is not hard to check that 
$$\tilde \Delta\big(\{\bo_C: C\subseteq Z\text{ is a closed subset} \}\big) = \check\CC^A \subseteq \BP_{\ell^\mq_\infty(\qp{A})}.$$
	Thus, for each $h\in \ell_\infty(Z;\BR)$, the hermitian atomic quantum-function $\tilde \Delta(h)$
	is $\check\CC^{A}$-compatible if and only if $\Delta(h^{-1}(F))\in \CC^A$, for any closed subset $F\subseteq \BR$. 
	In other words, 
	$$\tilde \Delta(C(Z;\BR)) = C^\mq_b(\qp{A})_\sa.$$ 
	Moreover, one can obtain from Example \ref{eg:Gel-trans} that $\check \tau^{-1}\circ \tilde \Delta^{-1}\circ \Theta_A:A\to \ell_\infty(Z)$ is the usual Gelfand transform. 
	From this, we have  $\Theta_A(A_\sa) = C^\mq_b(\qp{A})_\sa$. 
	
\smnoind 
(b) Similar to the consideration in Example \ref{eg:Gel-sp}(b), one has  
$$\CC^{\BM_2} = \big\{ \emptyset, \BP_{\BM_2}^{\min} \big\}\cup \big\{\{e\}: e\in \BP_{\BM_2}^{\min} \big\}.$$ 
Since $\theta^{\BP_{\BM_2}^{\min}}$ is an ortho-representation, we know that (see \eqref{eqt:def-wti-mu}) 
$$\wti{\theta^{\BP_{\BM_2}^{\min}}}(\emptyset) = 0 \quad \text{and} \quad  \wti{\theta^{\BP_{\BM_2}^{\min}}}\big(\BP_{\BM_2}^{\min}\big) = {\bigvee}_{e\in \BP_{\BM_2}^{\min}} \theta^{\BP_{\BM_2}^{\min}}(e) = 1.$$
Moreover, 
$\wti{\theta^{\BP_{\BM_2}^{\min}}}\big(\{e\}\big) =  \theta^{\BP_{\BM_2}^{\min}}(e)$ $(e\in \BP_{\BM_2}^{\min})$. 
Therefore, 
$$\check\CC^{\BM_2} = \{ 0, 1 \}\cup \Big\{\theta^{\BP_{\BM_2}^{\min}}(e): e\in \BP_{\BM_2}^{\min} \Big\}.$$ 

Consider $f\in \BP_{\BM_2}^{\min}$.
Then $1-f\in \BP_{\BM_2}^{\min}$. 
Let $F\subseteq \BR$ be a  closed subset. 
Since $\bo_F(p)\in \{0, p, 1-p, 1 \}$ for any projection $p$ in a von Neumann algebra, we know that 
$$\bo_F\big(\theta^{\BP_{\BM_2}^{\min}}(f)\big)\in \Big\{ 0 , \theta^{\BP_{\BM_2}^{\min}}(f), 1-\theta^{\BP_{\BM_2}^{\min}}(f), 1 \Big\} \subseteq \check\CC^{\BM_2}.$$ 
Hence, one has 
\begin{equation}\label{eqt:Theta-point-cont}
\theta^{\BP_{\BM_2}^{\min}}(f)\in \ell^\mq_\infty\big(\BP_{\BM_2}^{\min}\big)_\sa^{\check\CC^{\BM_2}}= C^\mq_b\big(\BP_{\BM_2}^{\min}\big)_\sa.
\end{equation}
On the other hand, Example \ref{eg:Q-comm}(c) tells us that 
$$\theta^{\BP_{\BM_2}^{\min}}(f) = \big(\Phi_e(f)\big)_{e\in \BP_{\BM_2}^{\min}} = \big(\Phi_0(f)\big)_{e\in \BP_{\BM_2}^{\min}}  \qquad (f\in \BP_{\BM_2}^{\min}),$$
where $\Phi_0(f):=  \big(\mu(f)\big)_{\mu\in \widehat{\BP_{\BM_2}^{\min}}^\BC}$ (which is independent of $e$). 

Now, let $n\in \BN\setminus \{1\}$ and  $f_1,\dots,f_n\in \BP_{\BM_2}^{\min}$ be distinct elements satisfying 
$$f_i f_j \neq 0 \quad \text{when}\quad  i\neq j.$$
We claim that $\theta^{\BP_{\BM_2}^{\min}}(f_1), \dots, \theta^{\BP_{\BM_2}^{\min}}(f_n)$ are linearly independent. 

Suppose on the contrary that $\lambda_1 \theta^{\BP_{\BM_2}^{\min}}(f_1) + \cdots + \lambda_n \theta^{\BP_{\BM_2}^{\min}}(f_n)  = 0$; i.e., 
\begin{equation}\label{eqt:lin-indep}
	\lambda_1 \Phi_0(f_1) + \cdots + \lambda_n \Phi_0(f_n) = 0,
\end{equation}
for some $\lambda_1,\dots, \lambda_n\in \BC\setminus \{0\}$. 
Pick any $p_1,\dots, p_n\in \BP_{\BM_2}^{\min}$ with 
\begin{equation}\label{eqt:req-of-p}
	p_ip_j \neq 0 \quad{and} \quad p_i\neq p_j \qquad (i\neq j).
\end{equation}
There is a bijection $\mu:\BP_{\BM_2}^{\min}\to \BP_{\BM_2}^{\min}$ with $\mu(f_i) = p_i$ $(i=1,\dots,n)$ and 
$$\mu(1- e) = 1-\mu(e) \qquad (e\in \BP_{\BM_2}^{\min}).$$
As Example \ref{eg:quant-pt-ord-set}(c), $\mu$ is an irreducible ortho-representation. The definition of $\Phi_0$ and \eqref{eqt:lin-indep} then imply
$$\lambda_1 p_1 + \cdots + \lambda_n p_n = 0.$$
However, this contradicts with the fact that $p_1,\dots, p_n$ are arbitrary chosen rank one projections satisfying \eqref{eqt:req-of-p} (note that $\lambda_1, \dots, \lambda_n$ are fixed before the choice of $p_1,\dots, p_n$).

The above claim, together with \eqref{eqt:Theta-point-cont}, tells us that the vector subspace spanned by $C^\mq_b\big(\BP_{\BM_2}^{\min}\big)_\sa$ is infinite dimensional. 
\end{eg}


\begin{lem}\label{lem:C-sigma}
Let $A$ be a unital $C^*$-algebra not having any $2$-dimensional irreducible $^*$-representation. 
Then 
\begin{align}
\check\CC^A 
& = \Big\{\big(\ddot{\pi}^e_\ms(p)\big)_{e\in \qp{A}} \in \BP_{{\bigoplus}^{\ell_\infty}_{e\in \qp{A}} \KB(\CH_{\pi^e_\ms})}: p\in \CC(A)\Big\} \label{eqt:check-C-A}\\
& = \Big\{\ddot\Theta_A(p) \in \BP_{\ell^\mq_\infty(\qp{A})}: p\in \CC(A)\Big\}\label{eqt:check-C-A-Theta}
\end{align}
where $\ddot{\pi}^e_\ms$ and $\ddot\Theta_A$ are as in Remark \ref{rem:symm}(a) and Proposition  \ref{prop:Gelf-tran}(b). 
\end{lem}
\begin{proof}
As $\BP_{A^{**}_\ba}$ is atomistic, one has $p= \bigvee \Xi(p)$ for every $p\in \BP_{A^{**}_\ba}$, where $\Xi$ is as in \eqref{eqt:def-Xi}. 
Suppose that $\pi$ is a Jordan $^*$-representation of $A$ that can be extended to a normal unital Jordan $^*$-representation $\ddot \pi$ of $A^{**}_\ba$ (see Remark \ref{rem:atomic}(b)).
We recall from \eqref{eqt:pi-circ} that 
$$\pi_\circ:=\ddot\pi|_{\qp{A}}$$
is an the ortho-representation. 
It follows from Corollary \ref{cor:pres-sup} and \eqref{eqt:def-wti-mu} that 
\begin{align}
	\ddot\pi(p) 
	& = \bigvee \ddot\pi\big(\Xi(p)\big) 
	= \bigvee \pi_\circ\big(\Xi(p)\big)  
 = \wti{\pi}_\circ\big(\Xi(p)\big) \quad (p\in \CC(A)). \label{eqt:tilde-mu-C}
\end{align}
On the other hand, by \eqref{eqt:def-check-CC}, Lemma \ref{lem:Q-Omega-B}(b), Remark \ref{rem:symm}(a)  and \eqref{eqt:iden-l-q-inf-2}, 
\begin{align}
	\check\CC^A 
	& = \Big\{\Big(\wti{\mu}(C)\Big)_{\mu\in \widehat{\qp{A}}^\BC(e); e\in \qp{A}} \in \BP_{\ell^\mq_\infty(\qp{A})}: C\in \CC^A\Big\}\nonumber\\
	& = \Big\{\Big(\wti{\mu}(C)\Big)_{\mu\in \{\pi^e_\circ, ((\pi^e)^\mc)_\circ\}; e\in \qp{A}} \in \BP_{\ell^\mq_\infty(\qp{A})}: C\in \CC^A\Big\}\nonumber\\
	& = \Big\{\Big(\wti{(\pi^e_\ms)_\circ}(C)\Big)_{e\in \qp{A}}\in \BP_{{\bigoplus}^{\ell_\infty}_{e\in \qp{A}}\KB(\CH_{\pi^e_\ms})}: C\in \CC^A\Big\}
\label{eqt:check-CC-B}.
\end{align}
As $\CC^A = \{\Xi(p): p\in \CC(A) \}$ (see \eqref{eqt:def-bar-CC}), we learn from \eqref{eqt:check-CC-B} that
\begin{align*}
	\check\CC^A 
	& = \Big\{\Big(\wti{(\pi^e_\ms)_\circ}\big(\Xi(p)\big)\Big)_{e\in \qp{A}} \in \BP_{{\bigoplus}^{\ell_\infty}_{e\in \qp{A}}\KB(\CH_{\pi^e_\ms})}: p\in \CC(A)\Big\}.
\end{align*}
Now, Relation \eqref{eqt:tilde-mu-C} gives the first equality in the statement. 
The second equality follows the definition of $\ddot\Theta_A$ as in \eqref{eqt:def-ddot-Theta}. 
\end{proof}


\begin{lem}\label{lem:omega-chi}
	Let $A$ be a unital $C^*$-algebra without $2$-dimensional irreducible $^*$-representation.
	If $e_1, e_2\in \qp{A}$ satisfying $\pi^{e_1} = \pi^{e_2}$ (see Notation \ref{ntn:representative}(d)), then $h(e_1) = h(e_2)$ for every $h\in C^\mq_{b}\big(\qp{A}\big)_\sa$. 
	\end{lem}
\begin{proof}
Consider an arbitrary closed subset $F\subseteq\BR$.
As in \eqref{eqt:iden-l-q-inf-2}, we have  
$$h\in \ell^\mq_\infty(\qp{A})_\sa^{\check \CC^A} \subseteq {\bigoplus}^{\ell_\infty}_{e\in \qp{A}}\KB(\CH_{\pi^e_\ms})_\sa,$$ 
and \eqref{eqt:check-C-A} produces $p\in \CC(A)$ that satisfies  $\bo_F(h) = \big(\ddot{\pi}^e_\ms(p)\big)_{e\in \qp{A}}$.
This means that $\bo_F(h(e)) = \ddot{\pi}^e_\ms(p)$ for all $e\in \qp{A}$. 
Since $\ddot \pi^{e_1} = \ddot \pi^{e_2}$, one has $\bo_F(h(e_1)) = \bo_F(h(e_2))$. 
From this, together with a standard approximation argument, we conclude that $h(e_1) = h(e_2)\in \KB(\CH_{\pi^{e_1}_\ms})_\sa= \KB(\CH_{\pi^{e_2}_\ms})_\sa$. 
\end{proof}


Let $\Phi_\ba^A$ be the universal atomic representation of $A$; i.e., $\Phi_\ba^A := {\bigoplus}_{\phi\in \widehat{A}}\, \phi$ (see Notation \ref{ntn:representative}(a)). 
Obviously, $\Phi_\ba^A$ extends uniquely to a  $^*$-isomorphism
\begin{equation}\label{eqt:normal-ext-of-univ-atom}
\ddot \Phi_\ba^A:= {\bigoplus}_{\phi\in \widehat{A}}\ \! \ddot \phi : A^{**}_\ba \to {\bigoplus}_{\phi\in \widehat{A}} \KB(\CH_\phi).
\end{equation}
Moreover, denote by $\Psi_\ba^A: A\to {\bigoplus}_{\pi\in \widetilde{A}}\, \KB(\CH_\pi)$
the Jordan $^*$-homomorphism: 
\begin{equation*}\label{eqt:def-psi}
	\Psi_\ba^A(a) := {\bigoplus}_{\pi\in \widetilde{A}}\, \pi(a) \qquad (a\in A). 
\end{equation*}
By Corollary \ref{cor:irred-Jord-rep}(c), $\Psi_\ba^A$ extends to a normal unital Jordan $^*$-homomorphism 
$$\ddot \Psi_\ba^A:={\bigoplus}_{\pi\in \widetilde{A}}\, \ddot \pi : A^{**}_\ba\to {\bigoplus}_{\pi\in \widetilde{A}}\KB(\CH_\pi).$$ Notice that $\ddot\Psi_\ba^A$ is an isometry, because $\widehat{A}\subseteq \widetilde{A}$.


\begin{thm}\label{thm:recover-A}
Let $A$ be a unital $C^*$-algebra without $2$-dimensional irreducible $^*$-representation.
 
\smnoind 
(a) $C^\mq_{b}(\qp{A})_\sa$ is a $JB$-subalgebra of $\ell^\mq_\infty(\qp{A})_\sa$,  and 
$\Theta_A$ restricts to a Jordan isomorphism from $A_\sa$ onto $C^\mq_{b}(\qp{A})_\sa$ (see Remark \ref{rem:symm}(e)).

\smnoind 
(b) The $C^*$-subalgebra $C^*(\qp{A})$ of $\ell^\mq_\infty(\qp{A})$ generated by $C^\mq_{b}(\qp{A})_\sa$
is the universal $C^*$-algebra of the $JB$-algebra $A_\sa$ (see \cite[Definition 4.37]{AS}). 
\end{thm}
\begin{proof}
For $[\phi]\in \widehat{A}$, one may fix $e(\phi)\in \qp{A}$ such that  (see Notation \ref{ntn:representative}(d)) 
\begin{equation}\label{eqt:pi-e(phi)}
\text{$\pi^{e(\phi)}$ is the representative of the class $[\phi]$.}
\end{equation}
From these fixed choices, we obtain a truncation map 
$$\Lambda_A:{\bigoplus}^{\ell_\infty}_{e\in \qp{A}}\KB(\CH_{\pi^e_\ms}) \to {\bigoplus}^{\ell_\infty}_{\phi\in \widehat{A}}\, \KB\big(\CH_{\pi^{e(\phi)}_\ms}\big).$$
Denote by $\widehat{A}^\#\subseteq \widehat{A}$ the subcollection consists of representations that are not one dimensional. 
Then, by Corollary \ref{cor:irred-Jord-rep}(b),  
\begin{equation}\label{eqt:wti-B-GNS}
	\wti{A} 
	= \big\{\pi^{e(\phi)}:\phi \in \widehat{A}^\#\big\}\cup \big\{(\pi^{e(\phi)})^\mc:\phi \in \widehat{A}^\# \big\} \cup (\widehat{A}\setminus \widehat{A}^\#),
\end{equation}
with the three subsets on the right being disjoint. 
By \eqref{eqt:iden-l-q-inf-1}  and \eqref{eqt:wti-B-GNS}, 
\begin{equation}\label{eqt:Delta-B}
\Lambda_A\big(\ell^\mq_\infty(\qp{A})\big) = {\bigoplus}^{\ell_\infty}_{\pi\in \wti{A}}\,  \KB(\CH_\pi).	
\end{equation}
Since $\Lambda_A$ is a normal unital $^*$-homomorphism, the above implies that
\begin{equation}\label{eqt:Delta-A-Cqb}
\Lambda_A\big(C^\mq_b(\qp{A})_\sa\big) = \Lambda_A\big(\ell_\infty^\mq(\qp{A})^{\check\CC^A}_\sa\big)\subseteq \Big({\bigoplus}^{\ell_\infty}_{\pi\in \wti{A}} \KB(\CH_\pi)\Big)_\sa^{\Lambda_A(\check \CC^A)}.
\end{equation}
Furthermore, by \eqref{eqt:check-C-A}, Remark \ref{rem:symm}(a) and  \eqref{eqt:wti-B-GNS},  
\begin{align}\label{eqt:Delta-B-C-B}
	\Lambda_A(\check \CC^A) 
	& = \Big\{\big(\ddot{\pi}^{e(\phi)}_\ms(p)\big)_{\phi\in \widehat{A}} \in \BP_{{\bigoplus}^{\ell_\infty}_{\phi\in \widehat{A}}\KB\big(\CH_{\pi^{e(\phi)}_\ms}\big)}: p\in \CC(A)\Big\}\nonumber\\
	& = \Big\{\big(\ddot{\pi}(p)\big)_{\pi\in \wti{A}} \in \BP_{{\bigoplus}^{\ell_\infty}_{\pi\in \wti{A}}\KB(\CH_{\pi})}: p\in \CC(A)\Big\}.
\end{align}

\smnoind 
(a) It is easy to check, via \eqref{eqt:def-Theta}, \eqref{eqt:def-pi-omega-d} and  \eqref{eqt:wti-B-GNS} that 
\begin{equation}\label{eqt:Delta-circ-Theta}
    \Lambda_A\circ \Theta_A = {\bigoplus}_{\phi\in \widehat{A}} \pi^{e(\phi)}_\ms = {\bigoplus}_{\pi\in \widetilde{A}}\, \pi = \Psi_\ba^A.
\end{equation}
This and the injectivity of $\Psi_\ba^A$ tell us that $\Theta_A$ is an injective Jordan $^*$-homomorphism.  
It remains to verify the equality:
\begin{equation}\label{eqt:rel-C-cont-sa-part1}
    \Theta_A(A_\sa) = C^\mq_{b}(\qp{A})_\sa.
\end{equation}

Indeed, for a closed subset $F\subseteq \BR$, we learn from Proposition \ref{prop:q-closed-proj}(a) that 
$$\bo_F(a) \in \CC(A) \qquad (a\in A_\sa).$$ 
One sees from this, \eqref{eqt:check-C-A-Theta} and the weak$^*$-continuity of $\ddot\Theta_A$ that 
\begin{equation}\label{eqt:Theta-A-subset}
\Theta_A(A_\sa)\subseteq \ell^\mq_\infty(\qp{A})_\sa^{\check\CC^A}  = C^\mq_{b}(\qp{A})_\sa.
\end{equation}
On the other hand, by Lemma \ref{lem:omega-chi}, the restriction of $\Lambda_A$ to $C^\mq_{b}(\qp{A})_\sa$ is injective (for each $e\in \qp{A}$, one sees from Notation \ref{ntn:representative}(d) that $\pi^e = \pi^{e(\phi^e)}$). 
Using this, as well as \eqref{eqt:Theta-A-subset},  in order to obtain \eqref{eqt:rel-C-cont-sa-part1}, it suffices to verify  
\begin{equation}\label{eqt:Lambda-A-Cqb}
\Lambda_A\big(C^\mq_{b}(\qp{A})_\sa\big) =  \Lambda_A\big(\Theta_A(A_\sa)\big).
\end{equation}
Moreover, by \eqref{eqt:Theta-A-subset} and \eqref{eqt:Delta-A-Cqb}, we have 
$$\Lambda_A \big(\Theta_A(A_\sa)\big) \subseteq \Lambda_A \big(C^\mq_{b}(\qp{A})_\sa\big) \subseteq \big({\bigoplus}_{\pi\in \widetilde{A}}^{\ell_\infty}\,  \KB(\CH_\pi)\big)_\sa^{\Lambda_A(\check\CC^A)}.$$
Therefore, for the verification of \eqref{eqt:Lambda-A-Cqb}, it is enough to establish the following inclusion (see \eqref{eqt:Delta-circ-Theta}):
\begin{equation}\label{eqt:rel-C-cont-sa-part2}
    \Big({\bigoplus}_{\pi\in \widetilde{A}}^{\ell_\infty}\,  \KB(\CH_\pi)\Big)_\sa^{\Lambda_A(\check\CC^A)} \subseteq \Lambda_A (\Theta_A(A_\sa)) = \Psi_\ba^A(A_\sa). 
\end{equation}

To get \eqref{eqt:rel-C-cont-sa-part2}, let us consider $(x_\pi)_{\pi \in \widetilde{A}}\in \big({\bigoplus}_{\pi\in \widetilde{A}}^{\ell_\infty} \KB(\CH_\pi)\big)_\sa^{\Lambda_A(\check\CC^A)}$. 
Let $F\subseteq \BR$ be a closed subset.
As $(x_\pi)_{\pi \in \widetilde{A}}$ is $\Lambda_A(\check\CC^A)$-compatible, Equality \eqref{eqt:Delta-B-C-B} give an element $r\in \CC(A)$ satisfying
\begin{equation}\label{eqt:1-F}
    \bo_F(x_\pi) = \ddot \pi(r) \qquad (\pi\in \widetilde{A}).
\end{equation}
If $\bo_F\big((x_\phi)_{\phi\in \widehat{A}}\big)$ is the functional calculus of $(x_\phi)_{\phi\in \widehat{A}}$ in $\bigoplus_{\phi\in \widehat{A}}^{\ell_\infty} \KB(\CH_\phi)$, then 
\begin{equation*}
\bo_F\big((x_\phi)_{\phi\in \widehat{A}}\big) = {\bigoplus}_{\phi\in \widehat{A}}\ \! \ddot \phi(r) =  \ddot\Phi_\ba^A(r).
\end{equation*}
Since $\ddot\Phi_\ba^A: A^{**}_\ba \to \bigoplus_{\phi\in \widehat{A}}^{\ell_\infty} \KB(\CH_\phi)$ is a $^*$-isomorphism, $F$ is an arbitrary closed subset of $\BR$ and $r\in \CC(A)\subseteq \BP_{A^{**}_\ba}$, Proposition \ref{prop:q-closed-proj}(b) produces an element $a\in A_\sa$ such that   
\begin{equation}\label{eqt:x-pi}
    (x_\phi)_{\phi \in \widehat{A}} = \Phi_\ba^A(a) = (\phi(a))_{\phi \in \widehat{A}}.
\end{equation}

In order to tackle $(x_\psi)_{\psi \in \wti{A}\setminus\widehat{A}}$, we note that $\pi \mapsto \pi^\op$ (see  \eqref{eqt:def-phi-op})
is a bijection from the collection of irreducible $^*$-anti-repre\-sentations of $A$
onto the collection of irreducible $^*$-representations of  $A^\op$. 
Hence,
\begin{equation}\label{eqt:hat-A-A-op}
    \widehat{A^\op} = \big\{[\psi^\op]: [\psi]\in \widetilde{A}\setminus \widehat{A}^\#\big\}
\end{equation}
(see \eqref{eqt:wti-B-GNS}). 
Thus, we may make the identification 
$$\Phi_\ba^{A^\op} = {\bigoplus}_{\psi\in \widetilde{A}\setminus \widehat{A}^\#} \psi^\op.$$ 
One obtains from this,  together with $\CC(A^\op) = \{p^\op:p\in \CC(A) \}$, that 
\begin{equation*}\label{eqt:q-closed-A-op}
\ddot\Phi_\ba^{A^\op}\big(\CC(A^\op)\big) = \big\{\big(\ddot{\psi}(p)\big)_{\psi\in \widetilde{A}\setminus \widehat{A}^\#}: p\in \CC(A) \big\}
\end{equation*}
(observe that $\ddot \psi^\op(p^\op) = \ddot \psi(p)$). 
By this and \eqref{eqt:1-F}, we know that  
$$\bo_F\big((x_\psi)_{\psi\in \widetilde{A}\setminus \widehat{A}^\#}\big) = \ddot\Phi_\ba^{A^\op}(s)$$
for an element $s\in \CC(A^\op)$. 
Similar to \eqref{eqt:x-pi}, Proposition \ref{prop:q-closed-proj}(b) gives an element $b\in A_\sa$ with  
$$\Phi_\ba^{A^\op}(b^\op) = (x_\psi)_{\psi\in \widetilde{A}\setminus \widehat{A}^\#}.$$ 
This means that 
\begin{equation}\label{eqt:x-phi}
    (x_\psi)_{\psi \in \widetilde{A}\setminus \widehat{A}^\#}  = (\psi^\op(b^\op))_{\psi \in \widetilde{A}\setminus \widehat{A}^\#} = (\psi(b))_{\psi \in \widetilde{A}\setminus \widehat{A}^\#}.
\end{equation}

To finalize this proof, we note that, by parts (a) and (b) of Lemma \ref{cor:irred-Jord-rep}, 
\begin{equation*}\label{eqt:hat-A-bij}
    [\phi]\mapsto [\phi^\mc]\quad \text{is a bijection from } \widehat{A} \text{ onto } \widetilde{A}\setminus \widehat{A}^\#. 
\end{equation*}
This, together with \eqref{eqt:1-F}, \eqref{eqt:x-pi} and \eqref{eqt:x-phi}, tells us that for each $[\phi]\in \widehat{A}$, 
$$\ddot \phi(r)  = \bo_F(\phi(a)) \quad \text{and}\quad \ddot \phi^\mc(r) = \bo_F(\phi^\mc(b)) ,$$
and the latter is the same as $\ddot \phi(r) = \bo_F(\phi(b))$. 
Consequently, 
$$\bo_F\big(\Phi_\ba^A(a)\big) = \ddot \Phi_\ba^A(r) = \bo_F\big(\Phi_\ba^A(b)\big)\in \BP_{{\bigoplus}_{\phi\in \widehat{A}} \KB(\CH_\phi)}.$$
By a standard approximation argument and the injectivity of $\Phi_\ba^A$, one has 
$$b = a.$$ 
Now, \eqref{eqt:x-pi} and \eqref{eqt:x-phi} give the required equality 
$$(x_\pi)_{\pi \in \widetilde{A}} = (\pi(a))_{\pi \in \widetilde{A}} = \Psi_\ba^A(a).$$ 

\smnoind 
(b) It is well-known that the $C^*$-algebra $D$ generated by $\Psi_\ba^A(A_\sa)$ is the universal $C^*$-algebra of the $JB$-algebra $A_\sa$. 
Since $\Lambda_A$ is a $^*$-homomorphism, we learn from \eqref{eqt:rel-C-cont-sa-part1} and \eqref{eqt:Delta-circ-Theta} that $\Lambda_A\big(C^*(\qp{A})\big)\subseteq D$. 
One may then show, using the universal property of $D$ and the injectivity of $\Lambda_A$, that $\Lambda_A$ induces a $^*$-isomorphism from $C^*(\qp{A})$ onto $D$.  
\end{proof}


Example \ref{eg:C-st-X}(b) tells us that it is possible that  $C^\mq_{b}(\qp{A})_\sa$ is much larger than $A_\sa$ when $A$ admits a $2$-dimensional irreducible $^*$-representation. 




\section{The main results}\label{sec:applications}


\subsection{Real linear $^*$-isomorphisms.}
In this subsection, we show that in some cases, one can recover the original $C^*$-algebra as a real $C^*$-algebra (in particular, as a $^*$-ring), from its Gelfand spectrum. 

\smnoind

Let us first give a connection between Jordan $^*$-homomorphisms and real linear $^*$-homomorphisms. 
Obviously, for $C^*$-algebras $B$ and $D$, the restriction of a real linear $^*$-homomorphism $\Psi:B\to D$ to the self-adjoint part $B_\sa$ is a Jordan homomorphism, and the complexification of this Jordan homomorphism is a Jordan $^*$-homomorphism from $B$ to $D$. 
Conversely, we have the following. 


\begin{lem}\label{lem:Jord-real-st-isom}
Suppose that $B$ and $D$ are  $C^*$-algebras such that the real $C^*$-subalgebra generated by $B_\sa$ is $B$.

\smnoind 
(a) If $\Phi:B\to D$ is an injective Jordan $^*$-homomorphism, then  
there is a unique injective real linear $^*$-homomorphism $\Gamma:B\to D$ with $\Gamma|_{B_\sa} = \Phi|_{B_\sa}$.
 
\smnoind 
(b) If the real $C^*$-subalgebra generated by $D_\sa$ is $D$ as well, then every Jordan isomorphism from $B_\sa$ onto $D_\sa$ extends uniquely to a real linear $^*$-isomorphism from $B$ onto $D$. 
\end{lem}
\begin{proof}
(a) The uniqueness follows from the generating assumption of $B_\sa$. 
Moreover, by applying Proposition \ref{prop:Storm-Thm-3.3} to the composition of $\Phi$ with the forgettable embedding $\kappa_D: D\to D^{**}$ as in  \eqref{def:kappa},  we have a central projection $z$ in the von Neumann subalgebra of $D^{**}$ generated by  $\Phi(B)$ such that $x\mapsto z \Phi(x)$ is a $^*$-homomorphism and $x\mapsto (1-z) \Phi(x)$ is a $^*$-anti-homomorphism. 
Define 
\begin{equation*}\label{eqt:def-Gamma}
	\Gamma(x) := z \Phi(x) + (1-z) \Phi(x^*) \qquad (x\in B).
\end{equation*}
Then $\Gamma:B\to D^{**}$ is an injective real linear $^*$-homomorphism satisfying
\begin{equation*}
	\Gamma(a) = \Phi(a) \qquad (a\in B_\sa).
\end{equation*}
As $\Gamma(B_\sa) = \Phi(B_\sa)\subseteq D_\sa$, the generating assumption gives $\Gamma(B)\subseteq D$. 

\smnoind 
(b) Suppose that $\Psi:B_\sa\to D_\sa$ is a Jordan isomorphism. 
Its complexification $\Phi:B\to D$ is an injective Jordan $^*$-isomorphism. 
If $\Gamma$ is the injective real linear $^*$-homomorphism as in part (a) above, then the generating assumption of $D_\sa$ as well as $\Phi(B_\sa) = D_\sa$ will imply that $\Gamma$ is bijective. 
\end{proof}

The injective assumption of $\Phi$ in part (a) above is not necessary, but in this case, $\Gamma$ may not be injective.

\begin{prop}\label{prop:real-C-st}
Let $A$ be a unital $C^*$-algebra having no $2$-dimensional irreducible $^*$-representation such that the real $C^*$-subalgebra generated by $A_\sa$ is $A$. 
There is a unique real linear $^*$-isomorphism $\Gamma_A$ from 
    $A$ onto the real $C^*$-subalgebra of $\ell_\infty^\mq(\qp{A})$ generated by $C^\mq_{b}(\qp{A})_\sa$ with $\Gamma_A|_{A_\sa} = \Theta_A|_{A_\sa}$. 	
\end{prop}
\begin{proof}
By Theorem \ref{thm:recover-A}(a), we know that $\Theta_A:A\to \ell^\mq_\infty(\qp{A})$ is an injective Jordan $^*$-homomorphism. 
Lemma \ref{lem:Jord-real-st-isom}(a) then gives a unique injective real linear $^*$-homomorphism $\Gamma_A:A\to \ell_\infty^\mq(\qp{A})$ satisfying 
$$\Gamma_A|_{A_\sa} = \Theta_A|_{A_\sa} \quad \text{and so,} \quad \Gamma_A(A_\sa) =\Theta_A(A_\sa) = C^\mq_{b}(\qp{A})_\sa.$$ 
	This, together with the generating assumption of $A_\sa$, tells us that $\Gamma_A$ is a real linear $^*$-isomorphism from $A$ onto the real $C^*$-subalgebra of $\ell_\infty^\mq(\qp{A})$ generated by $C^\mq_{b}(\qp{A})_\sa$. 
\end{proof}


Our next proposition gives some conditions under which the real $C^*$-subalgebra of a $C^*$-algebra $B$ generated by $B_\sa$ is the whole complex algebra $B$. 
Let us first study its baby version. 

\begin{lem}\label{lem:real-subalg-gen-sa}
Let $n\in \BN \setminus \{1\}$. 
If \textbf{either} 
\begin{enumerate}[(1)]
	\item $B = \BM_n(D)$ for a $C^*$-algebra $D$, \textbf{or},
	
	\item $B$ is a unital $n$-homogeneous $C^*$-algebra, 
\end{enumerate}
then the real $C^*$-subalgebra of $B$ generated by $B_\sa$ is the whole algebra $B$. 
\end{lem}
\begin{proof}
Denote by $\mathrm{Alg}(B_\sa)$ the real subalgebra generated by $B_\sa$.
The norm closure $B_0$ of $\mathrm{Alg}(B_\sa)$ is the real $C^*$-subalgebra generated by $B_\sa$. 

\smnoind
(1) We first consider the case when $B = \BM_2(D)$. 
Let $\{a_j\}_{j\in \KJ}$ be an approximate unit of $D$. 
Fix $j\in \KJ$.
For each $k\in \KJ$, one has 
\begin{align*}\label{eqt:getting-i}
	\begin{pmatrix}
		\mathrm{i}a_j a_k^2 & 0\\
		0 & 0
	\end{pmatrix}
	& = 
	\begin{pmatrix}
		0 & \mathrm{i}a_j\\
		-\mathrm{i}a_j & 0
	\end{pmatrix}
	\begin{pmatrix}
		0 & a_k\\
		a_k & 0
	\end{pmatrix}
	\begin{pmatrix}
		a_k & 0\\
		0 & 0
	\end{pmatrix}\in \mathrm{Alg}((\BM_2(D))_\sa). 
\end{align*}
Since the net $\Big\{\begin{pmatrix}
	\mathrm{i}a_j a_k^2 & 0\\
	0 & 0
\end{pmatrix}\Big\}_{k\in \KJ}$ in $\mathrm{Alg}((\BM_2(D))_\sa)$
will converge in norm  to $\begin{pmatrix}
	\mathrm{i}a_j  & 0\\
	0 & 0
\end{pmatrix}$, one has $\begin{pmatrix}
	\mathrm{i}a_j  & 0\\
	0 & 0
\end{pmatrix}\in B_0$. 
Moreover, as 
\begin{equation}\label{eqt:bot-right-i}
	\begin{pmatrix}
		0 & 0\\
		0 & \mathrm{i}a_ka_ja_k
	\end{pmatrix}
	= \begin{pmatrix}
		0 & a_k\\
		a_k & 0
	\end{pmatrix}
	\begin{pmatrix}
		\mathrm{i}a_j & 0\\
		0 & 0
	\end{pmatrix}
	\begin{pmatrix}
		0 & a_k\\
		a_k & 0
	\end{pmatrix},
\end{equation}
we see that 
$\begin{pmatrix}
	0 & 0\\
	0 & \mathrm{i}a_j
\end{pmatrix}$   
belongs to $B_0$.
Thus, $\begin{pmatrix}
	\mathrm{i}a_j & 0\\
	0 & \mathrm{i}a_j
\end{pmatrix}\in B_0$. 
This ensures that $B_0$ is closed under multiplication by the complex number $\mi$, and $B_0 = B$. 

Now, we consider $B = \BM_n(D)$ for some $n \geq 3$. 
By iteration using \eqref{eqt:bot-right-i}, we see that elements in $\BM_n(D)$ with only one non-zero entry $\mathrm{i}a_j$ that lies in the diagonal will belong to $B_0$. 
This ensures that $B_0=B$. 

\smnoind
(2) Let $Z$ be a compact Hausdorff space. 
By replacing the $\{a_j\}_{j\in \KJ}$ with the identity $1$ in the argument for Case (1) above (in this case no norm convergence is needed), one actually has 
\begin{equation}\label{eqt:unit-i}
	\mathrm{i}\in \mathrm{Alg}(\BM_n(C(Z))_\sa).
\end{equation}

Let $X:= \widehat{B}$, equipped with the Jacobson topology. 
Then $X$ is a compact Hausdorff space and there exists a locally trivial continuous bundle over $X$ with all fibres being $\BM_n$ such that $B$ is $^*$-isomorphic to the $C^*$-algebra of continuous section on this bundle (see \cite[Theorem 3.2]{Fell}). 

For $x\in X$, the local triviality gives an open neighbourhood $U_x$ of $x$ such that for each $h\in (\BM_n\otimes C_0(U_x))_\sa$, one has 
\begin{equation}\label{eqt:ext-to-B}
h = b|_{U_x} \quad \text{ for some }\quad b\in B_\sa.
\end{equation}
Choose an open set $V_x$ containing  $x$ with its closure $\overline{V_x}$ being a subset of $U_x$. 

The compactness of $X$ allows us to find $x_1,\dots, x_m\in X$ with 
$$X = {\bigcup}_{l=1}^m V_{x_l}.$$ 
Fix $l\in \{1,\dots,m\}$. 
By \eqref{eqt:unit-i}, the constant function $\mathrm{i}\in \BM_n\otimes C(\overline{V_{x_l}})$ belongs to $\mathrm{Alg}(\BM_n(C(\overline{V_{x_l}}))_\sa)$. 
In particular, 
$$\mathrm{i} = {\sum}_{k=1}^M \lambda_k\, f_{k,1}\cdots f_{k,N}$$
for some $M,N\in \BN$, $f_{k,j}\in \BM_n(C(\overline{V_{x_l}}))_\sa$ ($k\in \{1,\dots, M\}; j\in \{1,\dots,N\}$) and $\lambda_1,\dots, \lambda_M\in \BR$ (note that the identity function belongs to $\BM_n(C(\overline{V_{x_l}}))_\sa$). 
By extending each $f_{k,j}$ to an element in $(\BM_n\otimes C_0(U_x))_\sa$, 
one obtains from \eqref{eqt:ext-to-B} an element $a_l\in \mathrm{Alg}(B_\sa)$ satisfying 
$$a_l|_{\overline{V_x}} = \mathrm{i}.$$ 
Through the consideration of a partition of unity subordinate to $\{V_1, \dots, V_m\}$, we conclude that $\mathrm{i}\in \mathrm{Alg}(B_\sa)$. 
\end{proof}


\begin{prop}\label{prop:real-subalg-gen-sa}
	Let $B$ be the $C^*$-algebra inductive limit of a directed system of $C^*$-algebras of the form $\bigoplus_{k=1}^m B_k$, where each $B_k$ is either of the form $\BM_{n_k}(D_k)$ or a unital $n_k$-homogeneous $C^*$-algebra, for some $n_k \geq 2$. 

\smnoind 
(a)	The real $C^*$-subalgebra of $B$ generated by $B_\sa$ is the whole algebra $B$. 

\smnoind 
(b) If all $n_k$ in the above belong to  $\mathbb{N}\setminus \{1,2\}$, then $B$ will not have a non-zero $2$-dimensional $^*$-representation. 
\end{prop}
\begin{proof}
(a) Let us first note that by Lemma \ref{lem:real-subalg-gen-sa}, the real $C^*$-subalgebra of $\bigoplus_{k=1}^m B_k$ generated by $\bigoplus_{k=1}^m (B_k)_\sa$ is the whole algebra $\bigoplus_{k=1}^m B_k$.

Secondly, if $B_k = \BM_{n_k}(D_k)$ (respectively, $B_k$ is a unital $n_k$-homo\-geneous $C^*$-algebra) and the image of $B_k$ in $B$, denoted by $B_k'$, is non-zero, then $B_k'$ is of the form 
$\mathbb{M}_{n_k}(C_k)$ 
for a quotient $C^*$-algebra $C_k$ of $D_k$ (respectively, is a unital $n_k$-homogeneous $C^*$-algebra). 
Since the union of all such $C^*$-subalgebras $\bigoplus_{k=1}^m B_k'$ is norm dense in $B$. 
We know from the first case above (concerning directed sum) that the real $C^*$-subalgebra generated by $B_\sa$ coincides with $B$. 

\smnoind 
(b) As in the proof of part (a) above, there is an increasing family of $C^*$-subalgebras of $B$ of the form $\bigoplus_{k=1}^m B_k'$ whose union is norm dense in $B$. 
If $\pi$ is a $2$-dimensional $^*$-representation of $B$, then the restriction of $\pi$ on every $B_k'$ is zero, because $n_k \geq 3$. 
Now, the norm density implies that $\pi = 0$. 
\end{proof}


Proposition \ref{prop:real-subalg-gen-sa}(a) and Proposition \ref{prop:real-C-st} produce 
the following result.


\begin{thm}\label{thm:sum-unital}
Let $A$ be a unital $C^*$-algebra $A$ with no $2$-dimensional irreducible $^*$-representation.
If $A$ is the inductive limit of a system of $C^*$-algebras of the form $\bigoplus_{k=1}^m B_k$, where each $B_k$ is either of the form $\BM_{n_k}(D_k)$ or a unital $n_k$-homogeneous $C^*$-algebra with $n_k\geq 2$, then $A$ is real linear $^*$-isomorphic to the real $C^*$-subalgebra of $\ell_\infty^\mq(\qp{A})$ generated by $C^\mq_{b}(\qp{A})_\sa$. 
\end{thm}

Using Proposition \ref{prop:PS-min-proj}, one may rephrase the above as follows.
\begin{quotation}
\it 
If a unital $C^*$-algebra $A$ has no $2$-dimensional irreducible $^*$-representation and is the inductive limit of a system of $C^*$-algebras of the form $\bigoplus_{k=1}^m B_k$, where each $B_k$ is either of the form $\BM_{n_k}(D_k)$ or a unital $n_k$-homogeneous $C^*$-algebra with $n_k \geq 2$, then $A$ will be real linear $^*$-isomorphic to the real $C^*$-subalgebra of $\ell_\infty^\mq(\lsp{A})$ generated by $C^\mq_{b}(\lsp{A})_\sa$. 
\end{quotation}

\smnoind

The assumption of not having $2$-dimensional irreducible $^*$-representation in the above and in Theorem \ref{thm:sum-unital} will automatically hold if all $n_k$ are strictly greater than $2$ (because of Proposition \ref{prop:real-subalg-gen-sa}(b)).

\begin{cor}\label{cor:AH-alg}
Let $A$ be a unital AH-algebra. 

\smnoind
(a) $A$ is the $C^*$-algebra inductive limit of a directed system of $C^*$-algebras of the form $\bigoplus_{k=1}^m B_k$, where each $B_k$ a unital $n_k$-homogeneous $C^*$-algebra, for some $n_k \in \BN$. 

\smnoind
(b) If all $n_k$ in part (a) above are strictly bigger than 2, then $A$ is real linear $^*$-isomorphic to the real $C^*$-subalgebra of $\ell_\infty^\mq(\qp{A})$ generated by $C^\mq_{b}(\qp{A})_\sa$. 
\end{cor}

In fact, part (b) above follows from part (a) as well as Theorem \ref{thm:sum-unital}, together with Proposition \ref{prop:real-subalg-gen-sa}(b), while part (a) is very well-known (it is actually the reason behind the name AH-algebras).
However, for completeness, we will give a few words for part (a) (as we do not have an explicit reference for it).
Suppose that $Z$ is a compact Hausdorff space and $n\in \BN$. 
Since the trace on $\BM_n$ is continuous, every projection $p\in \BP_{\BM_n(C(Z))}$ can be written as $p = \sum_{k=1}^n p_k$. 
It follows from the continuity of $z\mapsto \mathrm{Tr}(p(z))$ that $p\BM_n(C(Z))p = \bigoplus_{k=1}^n B_k$, where $B_k$ is either $\{0\}$ or a $k$-homogeneous $C^*$-algebra.


\subsection{Algebras with isomorphic Gelfand spectra}
Let us end this article by giving a proof for Theorem \ref{thm:primitive} and Corollary \ref{cor:simp} in the introduction. 

\begin{thm}\label{thm:two-alg}
	Let $A_1$ and $A_2$ be unital $C^*$-algebras such that $A_1$ has no $2$-dimensional irreducible $^*$-representation.  
	Suppose that there is a bijection $\alpha:\lsp{A_1}\to \lsp{A_2}$ satisfying 
	$\alpha(\CT^{A_1}) = \CT^{A_2}$
	and 
	\begin{equation}\label{eqt:pre-Gel-sp}
	\text{if $P,Q\in \lsp{A_1}$, then $P \not\simeq_\bc Q$ if and only if $\alpha(P) \not\simeq_\bc \alpha(Q)$.}
	\end{equation}
	
	\smnoind
	(a) $A_1$ is Jordan $^*$-isomorphic to $A_2$. 
	
	\smnoind
	(b) If both $A_1$ and $A_2$ are of the form as in Theorem \ref{thm:sum-unital}, then there is a real linear $^*$-isomorphism $\Psi:A_1\to A_2$ such that 
	\begin{equation}\label{eqt:alpha-Psi}
	\alpha(P) = \Psi(P) \qquad (P\in \lsp{A_1}).
	\end{equation}

	\smnoind
	(c) Suppose that $A_1$ is prime (in particular, simple).
Then there is  either a (complex linear) $^*$-isomorphism $\Phi:A_1\to A_2$ satisfying 
	\begin{equation*}
		\alpha(P) = \Phi(P) \qquad (P\in \lsp{A_1})
	\end{equation*}
	or a (complex linear) $^*$-anti-isomorphism $\Phi:A_1\to A_2$ satisfying 
	\begin{equation*}
		\alpha(P) = \Phi(P^*) \qquad (P\in \lsp{A_1}).
	\end{equation*}
\end{thm}
\begin{proof}
Through the bijection $\Upsilon_{A_i}:\qp{A_i}\to \lsp{A_i}$ ($i=1,2$) as in \eqref{eqt:def-Upsilon-B},  
we get from Proposition \ref{prop:PS-min-proj} a bijection $\beta:\qp{A_1}\to \qp{A_2}$ such that 
\begin{equation}\label{eqt:beta2}
	\beta(\CC^{A_1}) = \CC^{A_2},
\end{equation}
and for $e,f\in \qp{A_1}$, one has $\alpha(L_e) = L_{\beta(e)}$ as well as  
\begin{equation}\label{eqt:beta1}
e f =0 \quad \text{if and only if} \quad \beta(e)  \beta(f) =0.
\end{equation}
It follows from Proposition \ref{prop:orth-bij} that there exists a Jordan $^*$-isomorphism 
\begin{equation}\label{eqt:Phi}
	\Phi:A_1\to A_2
\end{equation}
such that for each $e\in \qp{A_1}$, one has $\beta(e) = \Phi^{**}(e)$, and so, 
\begin{equation}\label{eqt:alpha-L-e}
	\alpha(L_e) = L_{\Phi^{**}(e)}.
\end{equation}

\smnoind
(a) The existence of $\Phi$ tells us that  $A_1$ is Jordan $^*$-isomorphic to $A_2$.

\smnoind
(b) 
For $i\in \{1,2\}$, let $\kappa_{A_i}:A_i\to A_i^{**}$ and $\gamma_{A_i}:A_i\to A_i^{\flat\flat}$ be as in  \eqref{eqt:kappa-and-gamma}, and consider 
$\iota_{A_i}:A_i^{**}\to A_i^{\flat\flat}$ 
to be the weak$^*$-continuous real linear $^*$-isomorphism given by Lemma \ref{lem:bidual-real-bidual}; in particular  
\begin{equation}\label{eqt:iota-circ-kappa}
	\iota_{A_i}\circ \kappa_{A_i} = \gamma_{A_i}. 
\end{equation} 
By definition,  for each bounded linear map $\varphi:A_1\to A_2$, 
$$\varphi^{\flat\flat}\circ \gamma_{A_1} = \gamma_{A_2}\circ \varphi \quad \text{and} \quad \varphi^{**}\circ \kappa_{A_1} = \kappa_{A_2}\circ \varphi.$$

Proposition \ref{prop:real-subalg-gen-sa}(a) tells us that, for $i=1,2$, the real $C^*$-subalgebra of $A_i$ generated by $(A_i)_\sa$ is $A_i$ itself. 
Hence, Lemma \ref{lem:Jord-real-st-isom}(b) produces a real linear $^*$-isomorphism $\Psi: A_1\to A_2$ such that $\Psi|_{(A_1)_\sa} = \Phi|_{(A_1)_\sa}$ (see \eqref{eqt:Phi}), and we learn from \eqref{eqt:iota-circ-kappa} that 
\begin{align*}
\Psi^{\flat\flat}(\iota_{A_1}(\kappa_{A_1}(a))) 
& = \Psi^{\flat\flat}(\gamma_{A_1}(a)) 
= \gamma_{A_2}(\Psi(a))\\
& = \iota_{A_2}(\kappa_{A_2}(\Phi(a)))
 = \iota_{A_2}(\Phi^{**}(\kappa_{A_1}(a)))\quad (a\in (A_1)_\sa). 
\end{align*}
A weak$^*$-continuity argument will then imply
\begin{equation}\label{eqt:Psi''-iota}
\Psi^{\flat\flat}(\iota_{A_1}(u)) = \iota_{A_2}(\Phi^{**}(u)) \qquad (u\in (A_1^{**})_\sa)
\end{equation}
Since $\iota_{A_2}(A_2^{**}) = A_2^{\flat\flat}$, we learn from Proposition  \ref{prop:real-st-isom-left-id}(b), \eqref{eqt:iota-circ-kappa}, \eqref{eqt:Psi''-iota}, \eqref{eqt:actual-form-of-L-q} and \eqref{eqt:alpha-L-e} that for each $e\in \qp{A_1}$, 
\begin{align*}
	\iota_{A_2}\big(\Omega_{A_2}\big(\kappa_{A_2}\big(\Psi(L_e)\big)\big)\big)
	& = \iota_{A_2}(z_{A_2})\big(A_2^{\flat\flat}\big(1-\Psi^{\flat\flat}(\iota_{A_1}(e))\big)\cap \gamma_{A_2}(A_2)\big)\\
	& 	 = \iota_{A_2}\Big(z_{A_2}\big(A_2^{**}(1-\Phi^{**}(e))\cap \kappa_{A_2}(A_2)\big)\Big)\\ 
& = \iota_{A_2}\big(\Omega_{A_2}\big(\kappa_{A_2}\big(L_{\Phi^{**}(e)}\big)\big)\big)\\ 
& = \iota_{A_2}\big(\Omega_{A_2}\big(\kappa_{A_2}\big(\alpha(L_e)\big)\big)\big). 
\end{align*}
Since $\iota_{A_2}$ is a bijection, one sees from Remark \ref{rem:atomic}(a) and Proposition \ref{prop:PS-min-proj} that $\alpha(L) = \Psi(L)$ for every $L\in \lsp{A_1}$. 

\smnoind
(c) \cite[Theorem H]{Hers} tells us that the Jordan $^*$-isomorphism $\Phi$ as in \eqref{eqt:Phi} is either a $^*$-isomorphism or a $^*$-anti-isomorphism. 
Thus, $A_1$ is $^*$-isomorphic to either $A_2$ or $A_2^\op$.
Moreover, we learn from \eqref{eqt:alpha-L-e} and \eqref{eqt:actual-form-of-L-q} that 
\begin{equation*}
	\alpha(L_e) = L_{\Phi^{**}(e)} = A_2^{**}(1-\Phi^{**}(e))\cap A_2 \qquad (e\in \BP_{A_1^{**}}^{\min}).
\end{equation*}
If $\Phi$ is a $^*$-isomorphism, then $\alpha(L_e) = \Phi^{**}(A_1^{**}(1-e)\cap A_1) = \Phi(L_e)$. 
If $\Phi$ is a $^*$-anti-isomorphism, then 
$\alpha(L_e) = \Phi^{**}((1-e)A_1^{**}\cap A_1) = \Phi(L_e^*).$ 
\end{proof}

Suppose that  $\beta:\qp{A_1}\to \qp{A_2}$ is a bijection satisfying both \eqref{eqt:beta2} and \eqref{eqt:beta1}. 
As a corresponding result of Theorem \ref{thm:two-alg}(b) (via Proposition \ref{prop:PS-min-proj}), 
\begin{quote}
	if $A_1$ and $A_2$ satisfy the hypothesis in Theorem \ref{thm:two-alg}(b), then there is a real linear $^*$-isomorphism $\Psi$ satisfying 
$$\Psi^{\flat\flat}(\iota_{A_1}(e)) = \iota_{A_2}(\beta(e)) \qquad (e\in \qp{A_1}).$$  
\end{quote}
As a corresponding result of Theorem \ref{thm:two-alg}(c), 
\begin{quote}
	if $A_1$ satisfies the hypothesis of Theorem \ref{thm:two-alg}(c), then there exists a complex linear map $\Phi$ which is either a $^*$-isomorphism or a $^*$-anti-isomorphism such that $\Phi^{**}(e) = \beta(e)$ $(e\in \qp{A_1})$.  
\end{quote}

\begin{cor}\label{cor:simple}
	Let $A_1$ and $A_2$ be unital $C^*$-algebras.
	Suppose that there is a bijection $\alpha:\lsp{A_1}\to \lsp{A_2}$ satisfying 
	$\alpha(\CT^{A_1}) = \CT^{A_2}$ and \eqref{eqt:pre-Gel-sp}. 

\smnoind
(a) If $A_1$ and $A_2$ are AH-algebras having the form as in Corollary \ref{cor:AH-alg}(b), then there is a real linear $^*$-isomorphism $\Psi:A_1\to A_2$ satisfying \eqref{eqt:alpha-Psi}. 
	
\smnoind
(b)	If $A_1$ is simple, then $A_1$ is $^*$-isomorphic to either $A_2$ or $A_2^\op$.
\end{cor}
\begin{proof}
(a) This follows directly from Theorem \ref{thm:two-alg}(b) and Proposition \ref{prop:real-subalg-gen-sa}(b). 

\smnoind
(b) If $A_1\not\cong \BM_2$, then the conclusion follows from Theorem \ref{thm:two-alg}(c). 
If $A_1\cong \BM_2$, then \cite[Corollary 4.8(b)]{DN} tells us  that $A_2\cong \BM_2$.

\end{proof}



\section*{Acknowledgement}

This work was partially supported by the Nankai Zhide Foundation and by National Natural Science Foundation of China (12671155).

\smnoind

None of the results in this article was done with the help of AI.  



\begin{thebibliography}{99}

\bibitem{Akemann68}
C. A. Akemann, Sequential convergence in the dual of a von Neumann algebra, Comm.\ Math.\ Phys.\ \textbf{7} (1968), 222--224.

\bibitem{Ake69}
C.A. Akemann, The General Stone-Weierstrass Problem, J. Funct. Anal. \textbf{4} (1969), 277--294.


\bibitem{Ake-left-id}
C.A. Akemann, Left ideal structure of $C^*$-algebras, J. Funct. Anal. \textbf{6} (1969), 305--317.

\bibitem{Ake71}
C.A. Akemann, A Gelfand representation theory for $C^*$-algebras,
Pacific J. Math. \textbf{39} (1971), 1--11.

\bibitem{APT73}
C.A. Akemann, G.K. Pedersen and J. Tomiyama, Multipliers of $C^*$-algebras,
J.\ Funct.\ Anal., \textbf{13} (1973), 277--301.

\bibitem{AS}
E.M. Alfsen and  F.W. Shultz, \emph{Geometry of state spaces of operator algebras}, Birkh\"{a}user (2003). 




\bibitem{Blackadar} 
B. Blackadar, \emph{Operator algebras :theory of $C^*$-algebras and von Neumann algebras}, Encyc. Math. Sci. \text{122}, Springer (2006).

\bibitem{Brown}
L. Brown, Semicontinuity and multipliers of $C^*$-algebras, Canad. J. Math. \textbf{40} (1988), 865-988.

\bibitem{BO}
N.P. Brown and N. Ozawa, 
\emph{$C^*$-algebras and finite-dimensional approximations}, Grad. Stud. in Math. \textbf{88}, Amer. Math. Soc. (2008).


\bibitem{BW92}
L.J. Bunce and J.D.M. Wright, The Mackey-Gleason problem, Bull. Amer. Math. Soc. (N.S.) \textbf{26} (1992), 288--293. 


\bibitem{Chr}
E. Christensen, Measures on projections and physical states, Comm. Math. Phys. \textbf{86} (1982), 529--538. 



\bibitem{Dav}
K.R. Davidson, \emph{$C^*$-algebras by example}, Fields Inst. Mono. \textbf{6}, Amer. Math. Soc. (1996).

\bibitem{DN}
C. Ding and C.K. Ng, Ortho-sets and Gelfand spectra, J. Phys. A \textbf{54} (2021), Article no.  295301. 

\bibitem{Dixm}
J. Dixmier, \emph{$C^*$-algebras}, North-Holland Math. Lib. \textbf{15}, North-Holland (1982).

\bibitem{Dye}
H.A. Dye, On the geometry of projections in certain operator algebras, Ann. Math. \textbf{61} (1955), 73--89.



\bibitem{Fell}
J.M.G. Fell, The structure of algebras of operator fields, Acta Math. \textbf{106} (1961), 233-280.



\bibitem{Goodearl}
K.R. Goodearl, \emph{Notes on real and complex $C^*$-algebras}, Shiva Math. Ser. \textbf{5}, Shiva Pub., (1982).

\bibitem{HS}
H. Hanche-Olsen and E. St\o rmer, \emph{Jordan Operator Algebras}, Pitman Publ. (1984). 

\bibitem{Hers}
I.N. Herstein, Jordan homomorphisms, Trans. Amer. Math. Soc. \textbf{81} (1956), 331--341.



\bibitem{Kad51}
R.V. Kadison, Isometries of operator algebras,
\textit{Ann.\ Math.}, \textbf{54}(1951) 325--338.


\bibitem{Li}
B. Li, \emph{Real operator algebras}, World Scientific (2003).


\bibitem{LNW-diam}
C.W. Leung, C.K. Ng and N.C. Wong, Tingley's problem for positive unit spheres of operator algebras and diametral relations, Trans. A.M.S. \textbf{378} (2026), 2695-2711. 


\bibitem{Lin}
H. Lin, \emph{$C^*$-algebra extensions of $C(X)$}, Mem. AMS \textbf{550}, Amer. Math. Soc. (1995).


\bibitem{Lin-loc-AH}
H. Lin, \emph{Locally AH algebras}, 
Mem. AMS \textbf{235}, Amer. Math. Soc.  (2015).


\bibitem{Ng}
C.K. Ng, Ortho-sets, diametral relations and von Neumann algebras, J. Phys. A \textbf{58} (2025), Article no.  255302. 


\bibitem{PV22}
J. Paseka and T. Vetterlein, Categories of orthogonality spaces, J. Pure Appl. Algebra \textbf{226} (2022), Article no.  106859.

\bibitem{PV27}
J. Paseka and T. Vetterlein, Dagger categories of orthosets and the complex Hilbert spaces, J. Math. Anal. Appl. \textbf{566} (2027), Paper No. 131050.


\bibitem{Ped79}
G.K. Pedersen (edited by S. Eilers and D. Olesen),
\emph{$C^*$-algebras and their automorphism groups}, 2nd ed., 
Academic Press (2018).

\bibitem{Ren}
J. Renault, \emph{A groupoid approach to $C^*$-algebras}, Lect. Notes in Math. \textbf{793}, Springer-Verlag (1980).

\bibitem{Rey25}
M. Reyes, A tour of noncommutative spectral theories, Notices Amer. Math. Soc. \textbf{72} (2025), 145-153.

\bibitem{Rord}
M. R\o rdam, A purely infinite AH-algebra and an application to AF-embeddability, Israel J. Math. \textbf{141} (2004), 61-82.

\bibitem{RS}
M. R\o rdam and E. St\o rmer, 
\emph{Classification of nuclear $C^*$-algebras: entropy in operator algebras}, Encyc. Math. Sci. \textbf{126}, Springer (2002).

\bibitem{Shu82}
F.W. Shultz, Pure states as a dual object for $C^*$-algebras, Comm. Math. Phys. \textbf{82} (1981/82), 497--509. 


\bibitem{Storm}
E. St\o rmer, On the Jordan structure of $C^*$-algebras, Trans. Amer. Math. Soc. \textbf{120} (1965), 438--447.

\bibitem{Take}
M. Takesaki, \emph{Theory of operator algebras I}, Springer-Verlag (1979).



\bibitem{Vet}
T. Vetterlein, Orthogonality spaces arising from infinite-dimensional complex Hilbert spaces, Int. J. Theor. Phys. \textbf{60} (2021), 727--738. 
\end{thebibliography}
\end{document}